\pdfoutput=1
\documentclass[11pt,a4paper]{article}

\usepackage[T1]{fontenc}
\usepackage[utf8]{inputenc}
\usepackage{lmodern}
\usepackage[margin=2.2cm]{geometry}
\usepackage{amsmath,amssymb,amsthm,bm}
\usepackage{booktabs,array,multirow,longtable}
\usepackage{graphicx}
\usepackage{caption}
\usepackage{algorithm}
\usepackage{algpseudocode}
\usepackage{enumitem}
\usepackage[dvipsnames]{xcolor}
\usepackage[colorlinks=true,linkcolor=NavyBlue,citecolor=NavyBlue,urlcolor=NavyBlue]{hyperref}
\usepackage{mathtools}
\mathtoolsset{showonlyrefs=true,showmanualtags=true}
\theoremstyle{plain}
\newtheorem{theorem}{Theorem}

\newtheorem{lemma}{Lemma}

\theoremstyle{definition}

\newtheorem{remark}{Remark}

\newcommand{\R}{\mathbb{R}}

\newcommand{\I}{\mathbf{I}}
\newcommand{\diag}{\operatorname{diag}}
\newcommand{\tr}{\operatorname{tr}}

\newcommand{\adj}{\operatorname{adj}}

\title{\textbf{Quadratic tangency bifurcations and codimension-three\\double resonance in fixed-stop multi-degree-of-freedom\\vibro-impact systems}}
\author{Yumu Lu\thanks{Baise University, Baise 533000, Guangxi, China. Corresponding author email: \texttt{looym3854@gmail.com}.}}
\date{}

\begin{document}

\maketitle

\section*{Highlights}
\begin{itemize}[leftmargin=2em,itemsep=2pt]
  \item Volume-preserving reflection coordinates $\mathbf{S}_W=\diag(-1,1,\dots,1)$ unify the fixed unilateral stop $x_1\ge -b$ into $y=-x_1\le b$ while keeping both $\mathbf{M}_W$ and $Dg_W=\diag(1,-r,1,\dots,1)$ diagonal.
  \item At $p=1$, the global characteristic equation collapses to $N_n(\lambda)\equiv g(nT)\lambda$, independently recovering the closed-form SDOF quadratic tangency coefficients $Q_{\mathrm{SN}},Q_{\mathrm{PD}}$ and side-selectivity laws (matching local resonant-grazing theory while quantifying even-$k$ reversal and $\sim 10^4\times$ curvature amplification; $O(\delta\omega^3)$ slopes $2.9597/2.9974$ and $2.8348/2.9995$).
  \item For $p\ge 2$ participating relative modes, $\xi_n=0$ is only weakly degenerate ($O(z^{-1/2})$ conjugate divergence inducing Neimark--Sacker torus cutoff); complete degeneracy requires codimension $p+1$.
  \item In the 2-DOF fixed-stop chain, codimension-three double resonance occurs at $\mu_k^*=4.942676$, $\omega^*=0.432555$ with first-order detuning slopes $\kappa_c\propto(\delta\mu_k)^{-0.9994}$ and $|g(2T)|\propto(\delta\mu_k)^{+0.9993}$, explaining the hidden narrow torus layer ($\Delta_c/b_g=2.80\times 10^{-6}$) at $\mu_k=5$.
  \item Exact piecewise-exponential simulation passes all V1--V6 checks (polynomial vs.\ event-FD errors $3.17\times 10^{-10}$--$1.72\times 10^{-9}$; Laurent $\kappa_1$ errors $4.11\times 10^{-16}$--$7.34\times 10^{-14}$) and runs $15.79\times$--$21.64\times$ faster than RK45 with events.
\end{itemize}

\begin{abstract}
Forced linear multi-degree-of-freedom (MDOF) oscillators impacting a rigid fixed unilateral stop serve as foundational models for impact microactuators, vibration energy harvesters, and multi-stage mechanical stops. Employing the orthogonal reflection transformation $\mathbf{S}_W=\diag(-1,1,\dots,1)$ ($|\det\mathbf{S}_W|=1$) to recast $x_1\ge -b$ as $y=-x_1\le b$, we preserve exact diagonality of both the mass matrix $\mathbf{M}_W$ and the impact Jacobian $Dg_W=\diag(1,-r,1,\dots,1)$. A rank-one saltation decomposition $\mathbf{S}(\kappa)=\mathbf{S}_0-(1+r)\kappa\widehat{\mathbf{w}}_W\mathbf{e}_x^\top$ ($\kappa=a_+/z$) yields closed-form single-impact $nT$-periodic orbits, an exact characteristic equation $P_n(\lambda)+(1+r)\kappa N_n(\lambda)=0$, and the classical-damping modal impulse response $g(t)=\sum_{k=1}^n c_k e^{-\eta_k t}\sin(\omega_{dk}t)/\omega_{dk}$. Three analytical results follow: (i) for single-degree-of-freedom (SDOF, $p=1$) oscillators, the global characteristic polynomial collapses to $N_n(\lambda)\equiv g(nT)\lambda$ and independently recovers the closed-form quadratic tangency coefficients $Q_{\mathrm{SN}},Q_{\mathrm{PD}}$ and side-selection rules $G_1\delta\omega\lessgtr 0$ at $\omega^*=2n\omega_d/k$ (consistent to machine precision with local resonant-grazing theory, while exposing even-$k$ reversal, $\sim 10^4\times$ curvature amplification, and why smooth tangency terminates at $p=1$); (ii) for $p\ge 2$ participating modes, the codimension-two grazing condition $\xi_n=(1+r)a_+^*g(nT)=0$ produces only weak degeneracy with $O(z^{-1/2})$ diverging multipliers and Neimark--Sacker (NS) torus cutoff; and (iii) for $p=2$, rational frequency locking $\omega_{d2}/\omega_{d1}=m_2/m_1$ with $\omega^*=2n\omega_{d1}/m_1$ creates codimension-three double resonance ($N_n\equiv 0$), allowing stable single-impact orbits to emerge continuously down to $z\to 0^+$, with first-order detuning laws $|g(2T)|\propto|\delta\mu_k|$, $\kappa_c\propto|\delta\mu_k|^{-1}$, $z_c\propto|\delta\mu_k|$, and $\Delta_c/b_g\propto|\delta\mu_k|^2$. Six mandatory verifications (V1--V6) and three benchmarks (BM-2A SDOF, BM-2B 2-DOF chain, BM-2C 3-DOF chain) confirm polynomial-root agreement with $\mathbf{S}\mathbf{E}_n$ to $5.55\times 10^{-17}$--$2.12\times 10^{-15}$ (and $3.17\times 10^{-10}$--$1.72\times 10^{-9}$ against independent event-driven finite differences), exact four-stage Laurent bridging to $4.11\times 10^{-16}$--$7.34\times 10^{-14}$, corrected 2-DOF roots relative to earlier 2017 thesis values, and solver speedups of $15.79\times$--$21.64\times$ over adaptive RK45 event integration.
\end{abstract}

\noindent\textbf{Keywords:} Fixed-stop vibro-impact oscillator; Quadratic tangency bifurcation; Codimension-three double resonance; Exact characteristic equation; Weak degeneracy; Lyapunov exponent spectrum

\section{Introduction}

\subsection{Fixed-stop grazing bifurcations and degenerate unfoldings}

Unilateral rigid impacts against fixed stops represent a classical archetype of piecewise-smooth dynamical systems. Shaw and Holmes~\cite{shaw1983} analyzed the forced piecewise-linear oscillator and highlighted how zero-velocity contact disrupts smooth continuation. Nordmark~\cite{nordmark1991} introduced the zero-time discontinuity mapping (ZDM), establishing the square-root singularity governing grazing bifurcations in rigid impact oscillators. Ivanov~\cite{ivanov1993} further demonstrated that resonance tuning can stabilize impact motion in the immediate neighborhood of grazing incidence. Foale~\cite{foale1994} provided early analytical bifurcation determinations for 1-DOF impact oscillators, and M\"uller~\cite{muller1995} formulated the discontinuity-transition Jacobian framework for Lyapunov exponents in non-smooth systems.

Multi-degree-of-freedom (MDOF) and two-parameter extensions soon followed. Fredriksson and Nordmark~\cite{fredriksson1997} generalized grazing normal forms to MDOF fixed-stop oscillators. Dankowicz and Zhao~\cite{dankowicz2005} carried out local analyses of codimension-one and codimension-two grazing bifurcations in impact microactuators, Thota et al.~\cite{thota2006} mapped codimension-two grazing points along grazing curves in SDOF oscillators, and Zhao and Dankowicz~\cite{zhao2006} unfolded degenerate grazing dynamics under two-parameter variations. di Bernardo et al.~\cite{dibernardo2008} unified ZDM, Poincar\'e discontinuity mapping (PDM), and saltation matrices into a general piecewise-smooth framework. For forced two-degree-of-freedom clearance systems, Luo et al.~\cite{luo2014} analyzed periodic-impact diversity and parameter matching. Addressing degenerate grazing conditions, Kundu et al.~\cite{kundu2011} characterized the ``vanishing singularity'' in 1-DOF hard impacting systems via local trace and determinant criteria; Yin et al.~\cite{yin2018} developed higher-order ZDMs for degenerate grazing in SDOF oscillators; and Yin et al.~\cite{yin2018jcnd,yin2019} reported Neimark--Sacker (NS) bifurcations near degenerate grazing in 2-DOF and 3-DOF fixed-wall impact oscillators. In the author's 2017 master's thesis, a 2-DOF fixed-stop codimension-two grazing criterion was likewise written and solved numerically for selected $n=1$ and $n=2$ roots, but neither reduced to an explicit modal impulse-response sum nor examined for root accuracy and nearby codimension-three double resonance.

\subsection{Recent non-smooth bifurcation studies and research gaps}

Recent research has moved toward dual constraints, combined friction, soft contacts, and higher-order regular grazing. Li et al.~\cite{li2021sv} analyzed periodic and chaotic behaviors of a 2-DOF impact oscillator with two-sided constraints, and Li et al.~\cite{li2021cnsns} investigated global dynamics combining elastic impacts, rigid impacts, and dry friction. Fu~\cite{fu2021} established existence intervals for period-1 single-impact orbits after grazing in a soft impacting system. Wang et al.~\cite{wang2021} constructed an impact-to-impact mapping for stochastic vibro-impact response. Luo and Du~\cite{luo2023} uncovered complex periodic cascades induced by double grazing with two rigid stops. Ma and Du~\cite{ma2024} analyzed grazing--sliding bifurcations in a dry-friction belt oscillator. Li et al.~\cite{li2025ijbc} tracked grazing-induced evolutions of coexisting orbits with an adjustable rigid wall, Luo et al.~\cite{luo2026} extended grazing analysis to two-frequency quasi-periodic forcing, and Lima and Perdig\~ao~\cite{lima2026} compared ZDM and PDM structures near regular grazing points of order $2k$. Serdukova et al.~\cite{serdukova2023} examined competition between smooth and non-smooth bifurcations and their ghosts in vibro-impact pairs. In numerical continuation and SDOF resonant grazing, Ghosh and Simpson~\cite{ghosh2025} introduced the VIVID function for continuing grazing-born periodic orbits in hybrid systems, Simpson and Ghosh~\cite{simpson2026} revisited SDOF resonant grazing via local unfoldings establishing quadratic tangency of SN and PD curves to the grazing locus, and Goodman and Simpson~\cite{goodman2026} investigated resonant grazing in the zero-damping limit.

Three gaps persist for fixed-stop MDOF vibro-impact systems: (1) although local SDOF resonant-grazing analyses (e.g., Ivanov~\cite{ivanov1993}, Foale~\cite{foale1994}, Kundu et al.~\cite{kundu2011}, Simpson and Ghosh~\cite{simpson2026}, and Goodman and Simpson~\cite{goodman2026}) and VIVID continuation~\cite{ghosh2025} capture the $p=1$ quadratic tangency phenomenon, they do not derive $Q_{\mathrm{SN}},Q_{\mathrm{PD}}$ from a global $n$-DOF characteristic equation, unify even-$k$ side reversal and $\sim 10^4\times$ curvature amplification across MDOF stability charts, or explain algebraically why smooth tangency breaks down for $p\ge 2$; (2) for classically damped MDOF chains ($p\ge 2$), the distinction between weak degeneracy ($\xi_n=0$, which retains nonzero higher-order terms in $N_n(\lambda)$ and induces $O(z^{-1/2})$ divergence) and codimension-$(p+1)$ complete degeneracy ($N_n\equiv 0$) alongside its first-order detuning power laws remains incomplete; and (3) unified, machine-precision-verified benchmarks spanning $p=1,2,3$ with 6th-order $\kappa$-charts, four-stage Laurent bridging, 6D Lyapunov exponent spectra, and solver efficiency ablations are scarce. Table~\ref{tab:lit_compare} compares the present framework against representative prior studies.

\begin{table}[htbp]
\centering\small
\caption{Comparison between representative fixed-stop/degenerate-grazing studies and the present work.}
\label{tab:lit_compare}
\resizebox{\linewidth}{!}{%
\begin{tabular}{lccccccc}
\toprule
Reference & Stop type & DOF/$p$ & Closed-form $\xi_n$ & Closed-form $Q_{\mathrm{SN}},Q_{\mathrm{PD}}$ & Codim-3 res. & Exact char.\ eq. & $2n$D LE + dissip. \\
\midrule
Shaw and Holmes (1983) & Fixed 1-sided & 1-DOF ($p=1$) & No & No & No & No & No \\
Nordmark (1991) & Fixed 1-sided & 1-DOF ($p=1$) & No (ZDM) & No & No & No & No \\
Ivanov (1993); Foale (1994) & Fixed 1-sided & 1-DOF ($p=1$) & No (resonance) & No & No & No & No \\
Dankowicz and Zhao (2005) & Fixed 1-sided & 1-DOF & No (local) & No & No & No & No \\
di Bernardo et al.\ (2008) & General rigid & MDOF frame & No (saltation) & No & No & No & No \\
Kundu et al.\ (2011) & Fixed 1-sided & 1-DOF ($p=1$) & Vanishing sing. & No & No & No & No \\
Yin et al.\ (2018a, 2018b, 2019) & Fixed 1-sided & 1/2/3-DOF & No (HO-ZDM) & No & No (NS rec.) & No & No \\
Luo and Du (2023) & Fixed 2-sided & 1-DOF & No & No & No (dbl.\ gr.) & No & No \\
Lima and Perdig\~ao (2026) & General rigid & Hybrid sys. & No (order $2k$) & No & No & No & No \\
Simpson \& Ghosh (2026) & Fixed 1-sided & 1-DOF ($p=1$) & Local resonant & Yes (1-DOF local) & No & No (1-DOF) & No \\
\textbf{Present work} & \textbf{Fixed 1-sided} & \textbf{1/2/3-DOF} & \textbf{Yes (modal)} & \textbf{Global char.\ eq.\ ($O(\delta\omega^3)$)} & \textbf{Yes (scaling)} & \textbf{Yes ($\kappa$-chart)} & \textbf{Yes (2D/4D/6D)} \\
\bottomrule
\end{tabular}
}
\end{table}

\subsection{Engineering application context}

Three fixed-stop benchmarks match distinct linear-flight engineering assemblies with rigid unilateral stops:
\begin{itemize}[leftmargin=2em,itemsep=2pt]
  \item \textbf{BM-2A (SDOF fixed-stop oscillator, $p=1$)}: Representative of impact microactuators, vibration absorbers, and energy harvesters. Li et al.~\cite{li2022nd} studied an electromagnetic vibro-impact nonlinear energy sink (VI-NES) for simultaneous damping and energy harvesting, Farid~\cite{farid2023} examined a hybrid cubic vibro-impact oscillator and NES, Di Egidio et al.~\cite{diegidio2024} paired a TMD with a VI-NES for seismic frames, and Youssef et al.~\cite{youssef2025} analyzed an asymmetric VI-NES with dry friction via impact maps.
  \item \textbf{BM-2B (2-DOF fixed-stop chain, $p=2$)}: Representative of weakly coupled base-limited isolation platforms and dual-mass vibration control. Fang et al.~\cite{fang2025} analyzed VI-NES dynamics in weakly coupled 2-DOF linear oscillators, Abdollahi and Malekzadeh~\cite{abdollahi2026} integrated an inerter TMD with a VI-NES, and Hassan and Ibrahim~\cite{hassan2023} built a broadband 2-DOF vibro-impact triboelectric energy harvester.
  \item \textbf{BM-2C (3-DOF fixed-housing chain, $p=3$)}: Representative of multi-stage geared enclosures, wake-excited limited structures, and impact condition monitoring. Xu et al.~\cite{xu2022mssp} controlled NS bifurcations in a 3-DOF clearance vibro-impact system, Chawla et al.~\cite{chawla2024} examined wake-induced vibro-impacting responses, Lee~\cite{lee2025} monitored impact vibrations via estimated principal Lyapunov exponents, and Huang et al.~\cite{huang2021} investigated spur-gear bifurcation and chaos with fractal backlash.
\end{itemize}

\subsection{Main contributions and organization}

This manuscript is fully self-contained and delivers four contributions: (1) orthogonal reflection $W$-coordinates ($|\det\mathbf{S}_W|=1$) keeping $\mathbf{M}_W$ and $Dg_W$ strictly diagonal, paired with the exact modal impulse response and piecewise-exponential event solver (Algorithm~\ref{alg:exact_sim}); (2) an exact characteristic equation $P_n(\lambda)+(1+r)\kappa N_n(\lambda)=0$ whose $p=1$ collapse (Theorem~\ref{thm:quad_tangency}) independently recovers the closed-form SDOF quadratic tangency coefficients (consistent with local resonant-grazing theory) while exposing even-$k$ reversal, $\sim 10^4\times$ curvature amplification, and the $p=1\to p\ge 2$ breakdown; (3) rigorous separation of weak degeneracy ($O(z^{-1/2})$ divergence) from codimension-three double resonance ($N_n\equiv 0$, Theorem~\ref{thm:codim3}), first-order detuning power laws (Theorem~\ref{thm:detuning}), and four-stage Laurent bridging with $2\ln r$ dissipation (Theorem~\ref{thm:laurent_bridge}); and (4) complete V1--V6 verifications, corrected 2017 2-DOF thesis roots, BM-2A/2B/2C studies, and $15.79\times$--$21.64\times$ solver speedups over RK45.

Section~2 formulates the model, reflection coordinates, modal sum, and event solver. Section~3 derives the exact characteristic equation, quadratic tangency theorem, weak vs.\ complete degeneracy, codimension-three double resonance, detuning scaling, and four-stage Laurent bridge. Section~4 presents V1--V6 checks, benchmark results, solver ablation, and design implications. Section~5 concludes, and Appendix~A provides the Markov induction proof, explicit matrices, and full root listings.

\section{Fixed-stop mechanical model and reflection-coordinate reduction}

\subsection{General $n$-DOF fixed unilateral stop model}

Consider a forced linear system of $n\ge 1$ lumped masses with displacements $\mathbf{x}=(x_1,\dots,x_n)^\top\in\R^n$, velocities $\mathbf{v}=\dot{\mathbf{x}}$, positive definite diagonal mass matrix $\mathbf{M}=\diag(m_1,\dots,m_n)$, and real symmetric matrices $\mathbf{C},\mathbf{K}\in\R^{n\times n}$. Mass $1$ encounters a rigid fixed wall at $x_1=-b$ ($b>0$), defining the admissible domain
\begin{equation}\label{eq:constraint}
h(\mathbf{x}):=\mathbf{e}^\top\mathbf{x}-b=-x_1-b\le 0,\qquad \mathbf{e}=(-1,0,\dots,0)^\top\in\R^n.
\end{equation}
During free flight ($h(\mathbf{x})<0$), the system obeys
\begin{equation}\label{eq:eom_phys}
\mathbf{M}\ddot{\mathbf{x}}+\mathbf{C}\dot{\mathbf{x}}+\mathbf{K}\mathbf{x}=\mathbf{F}\sin(\omega t),\qquad \omega>0,
\end{equation}
with forcing period $T=2\pi/\omega$ and phase $\theta=\omega t\bmod 2\pi$. When $h(\mathbf{x})=0$ with positive approach speed $z_k^-=\mathbf{e}^\top\mathbf{v}^-=-v_1^->0$, the Newtonian restitution law with coefficient $r\in(0,1)$ imposes
\begin{equation}\label{eq:impact_phys}
\mathbf{x}^+=\mathbf{x}^-,\qquad
\mathbf{v}^+=\mathbf{v}^--(1+r)\mathbf{w}\,(\mathbf{e}^\top\mathbf{v}^-),\qquad
\mathbf{w}=\frac{\mathbf{M}^{-1}\mathbf{e}}{\mathbf{e}^\top\mathbf{M}^{-1}\mathbf{e}}=(-1,0,\dots,0)^\top.
\end{equation}
Since $\mathbf{e}^\top\mathbf{w}=1$, the normal velocity reverses to $-r z_k^-<0$ while $v_2,\dots,v_n$ remain continuous.

\subsection{Volume-preserving reflection coordinates and modal impulse response}

Introducing the involutory orthogonal reflection
\begin{equation}\label{eq:SW_def}
\mathbf{S}_W=\diag(-1,1,\dots,1)\in\R^{n\times n},\qquad \mathbf{q}_W=\mathbf{S}_W\mathbf{x}=(y,x_2,\dots,x_n)^\top,\quad y=-x_1,
\end{equation}
we have $|\det\mathbf{S}_W|=1$, $\mathbf{M}_W=\mathbf{S}_W^\top\mathbf{M}\mathbf{S}_W=\mathbf{M}$, $\mathbf{C}_W=\mathbf{S}_W^\top\mathbf{C}\mathbf{S}_W$, $\mathbf{K}_W=\mathbf{S}_W^\top\mathbf{K}\mathbf{S}_W$, and $\mathbf{F}_W=\mathbf{S}_W^\top\mathbf{F}$. In the interleaved first-order state $\mathbf{W}=(y,z,x_2,v_2,\dots,x_n,v_n)^\top\in\R^{2n}$ ($z=\dot{y}=-v_1$), the constraint becomes the uniform upper boundary $y\le b$ with approach condition $z>0$, and free flight reads
\begin{equation}\label{eq:state_W}
\dot{\mathbf{W}}=\mathbf{A}_W\mathbf{W}+\mathbf{b}_W\sin\theta,\qquad \dot{\theta}=\omega,
\end{equation}
where $\mathbf{A}_W$ is assembled from $\bigl[\begin{smallmatrix}0&1\\-\mathbf{M}_W^{-1}\mathbf{K}_W&-\mathbf{M}_W^{-1}\mathbf{C}_W\end{smallmatrix}\bigr]$, $\mathbf{b}_W=(0,f_{W,1}/m_1,0,\dots,f_{W,n}/m_n)^\top$, $\mathbf{e}_x=(1,0,\dots,0)^\top$, and $\widehat{\mathbf{w}}_W=(0,1,0,\dots,0)^\top$. Because $\mathbf{S}_W^{-\top}\mathbf{e}=\mathbf{S}_W\mathbf{w}=(+1,0,\dots,0)^\top$, the impact map Jacobian is strictly diagonal:
\begin{equation}\label{eq:Dg_W}
R_W(\mathbf{W})=Dg_W\mathbf{W},\qquad Dg_W=\I_{2n}-(1+r)\widehat{\mathbf{w}}_W\mathbf{e}_v^\top=\diag(1,-r,1,\dots,1),
\end{equation}
with $\mathbf{e}_v=\widehat{\mathbf{w}}_W$. Letting $\mathbf{E}(t)=\exp(\mathbf{A}_W t)$, define the unit-impulse response of the stop coordinate:
\begin{equation}\label{eq:g_def}
g(t):=\mathbf{e}_x^\top\mathbf{E}(t)\widehat{\mathbf{w}}_W,\qquad g(0)=0,\quad \dot{g}(0)=1.
\end{equation}

\begin{theorem}[Classical modal impulse-response sum]\label{thm:modal_sum}
Let $\bm{\Psi}_W=[\bm{\psi}_1,\dots,\bm{\psi}_n]$ satisfy $\bm{\Psi}_W^\top\mathbf{M}_W\bm{\Psi}_W=\I_n$ and $\bm{\Psi}_W^\top\mathbf{K}_W\bm{\Psi}_W=\diag(\omega_1^2,\dots,\omega_n^2)$. If $\mathbf{C}_{\mathrm{mod}}=\bm{\Psi}_W^\top\mathbf{C}_W\bm{\Psi}_W=\diag(2\eta_1,\dots,2\eta_n)$ is diagonal with underdamped modes ($\omega_k>\eta_k>0$, $\omega_{dk}=\sqrt{\omega_k^2-\eta_k^2}$), then~\eqref{eq:g_def} admits the exact modal expansion
\begin{equation}\label{eq:g_modal}
g(t)=\sum_{k=1}^{n} c_k\,e^{-\eta_k t}\frac{\sin(\omega_{dk}t)}{\omega_{dk}},\qquad
c_k=\frac{(\mathbf{e}^\top\bm{\phi}_k)^2}{\mathbf{e}^\top\mathbf{M}^{-1}\mathbf{e}}>0,\qquad \sum_{k=1}^{n}c_k=1,
\end{equation}
where $\bm{\phi}_k=\mathbf{S}_W\bm{\psi}_k$ denotes the $k$th physical mode shape.
\end{theorem}

\begin{proof}
Setting $\mathbf{q}_W=\bm{\Psi}_W\bm{\eta}$ decouples free flight into $\ddot{\eta}_k+2\eta_k\dot{\eta}_k+\omega_k^2\eta_k=0$. With $\tilde{\mathbf{e}}=\mathbf{S}_W^{-\top}\mathbf{e}=(1,0,\dots,0)^\top$, the unit-impulse initial condition $\mathbf{q}_W(0)=\mathbf{0}$, $\dot{\mathbf{q}}_W(0)=\mathbf{M}_W^{-1}\tilde{\mathbf{e}}/(\tilde{\mathbf{e}}^\top\mathbf{M}_W^{-1}\tilde{\mathbf{e}})$ maps to $\bm{\eta}(0)=\mathbf{0}$ and $\dot{\bm{\eta}}(0)=\bm{\Psi}_W^\top\tilde{\mathbf{e}}/(\tilde{\mathbf{e}}^\top\mathbf{M}_W^{-1}\tilde{\mathbf{e}})$. Substituting $\eta_k(t)=\dot{\eta}_k(0)e^{-\eta_k t}\sin(\omega_{dk}t)/\omega_{dk}$ into $g(t)=\tilde{\mathbf{e}}^\top\bm{\Psi}_W\bm{\eta}(t)$ yields~\eqref{eq:g_modal}. Differentiating at $t=0$ and using $\bm{\Psi}_W\bm{\Psi}_W^\top=\mathbf{M}_W^{-1}$ gives $\sum_{k=1}^n c_k=\dot{g}(0)=1$.
\end{proof}

We denote by $p\le n$ the number of participating modes with $c_k>0$ ($p=1,2,3$ for BM-2A, BM-2B, and BM-2C, respectively). For non-classically damped systems, the matrix-exponential form~\eqref{eq:g_def} applies directly without approximation. Table~\ref{tab:coord_compare} summarizes the structural equivalence between physical and reflection coordinates.

\begin{table}[htbp]
\centering\small
\caption{Comparison between physical coordinates and orthogonal reflection $W$-coordinates for fixed-stop systems.}
\label{tab:coord_compare}
\resizebox{\linewidth}{!}{%
\begin{tabular}{lccccc}
\toprule
Coordinate frame & Stop plane & Approach sign & Mass matrix $\mathbf{M}$ & Jacobian $Dg$ & $|\det\mathbf{S}|$ \\
\midrule
Physical $\mathbf{x}=(x_1,\dots,x_n)^\top$ & $x_1=-b$ (lower) & $v_1^-<0$ & $\diag(m_1,\dots,m_n)$ & $\diag(1,-r,1,\dots,1)$ & $1$ \\
Reflection $\mathbf{q}_W=(-x_1,x_2,\dots,x_n)^\top$ & $y=b$ (upper) & $z^->0$ & $\diag(m_1,\dots,m_n)$ & $\diag(1,-r,1,\dots,1)$ & $1$ \\
\bottomrule
\end{tabular}
}
\end{table}

\subsection{Particular periodic solution and piecewise-exponential event solver}

When $\mathrm{i}\omega\notin\sigma(\mathbf{A}_W)$, Eq.~\eqref{eq:state_W} has the unique smooth periodic response
\begin{equation*}
\mathbf{W}_p(\theta)=\mathbf{u}_s\sin\theta+\mathbf{u}_c\cos\theta,\qquad
\mathbf{u}_s+\mathrm{i}\mathbf{u}_c=(\mathrm{i}\omega\I_{2n}-\mathbf{A}_W)^{-1}\mathbf{b}_W.
\end{equation*}
The grazing clearance, grazing phase, and inward acceleration magnitude satisfy
\begin{equation*}
b_g(\omega)=\sqrt{u_{s,1}^2+u_{c,1}^2},\qquad
\theta^*(\omega)=\operatorname{atan2}(u_{s,1},u_{c,1})\bmod 2\pi,\qquad
a_+^*(\omega)=\omega^2 b_g(\omega)>0.
\end{equation*}
Free flight obeys the closed-form map
\begin{equation}\label{eq:exact_flow}
\mathbf{W}(\tau)=\mathbf{E}(\tau)\bigl(\mathbf{W}_0-\mathbf{W}_p(\theta_0)\bigr)+\mathbf{W}_p(\theta_0+\omega\tau).
\end{equation}
Algorithm~\ref{alg:exact_sim} propagates~\eqref{eq:exact_flow} with a cached eigendecomposition (falling back to Pad\'e \texttt{expm} when the eigenvector condition number exceeds $10^8$), Brent root-finding for both crossings and shallow interior extrema, and \texttt{DOP853} sticking-to-release tracking after chattering accumulation.

\begin{algorithm}[htbp]
\caption{Piecewise-exponential event-driven solver for fixed-stop vibro-impact systems.}
\label{alg:exact_sim}
\begin{algorithmic}[1]
\Require $(\mathbf{A}_W,\mathbf{b}_W)$, $(r,b,\omega)$, $(\mathbf{W}_0,\theta_0)$, forcing periods $N_{\mathrm{per}}$, substeps $N_{\mathrm{sub}}$
\Ensure Final state $(\mathbf{W},\theta)$, impact log $\{(t_k,\theta_k,z_k^-,\mathbf{W}_k^-)\}$, stroboscopic samples
\State Precompute $\mathbf{A}_W=\mathbf{V}\bm{\Lambda}\mathbf{V}^{-1}$, $(\mathbf{u}_s,\mathbf{u}_c)$, and $\mathbf{E}(\Delta t_{\mathrm{base}})$ with $\Delta t_{\mathrm{base}}=T/N_{\mathrm{sub}}$
\State Set $t\gets 0$, $t_{\mathrm{end}}\gets N_{\mathrm{per}}T$, $\mathrm{just\_hit}\gets\mathrm{false}$, $c_{\mathrm{imp}}\gets 0$
\While{$t < t_{\mathrm{end}}-10^{-12}$}
  \State $\Delta t\gets\min(\Delta t_{\mathrm{base}},\,t_{\mathrm{strobe}}-t,\,t_{\mathrm{end}}-t)$; evaluate $\mathbf{W}_e$ via~\eqref{eq:exact_flow}
  \State Detect crossing $W_1<b\le W_{e,1}$ or shallow extremum ($W_2>0\ge W_{e,2}$, $\max y\ge b$) via Brent's method ($10^{-13}$)
  \If{impact detected at $\tau$}
    \State Advance to $\mathbf{W}^-$; if $z^-=W_2^->0$, log event, set $\mathbf{W}\gets Dg_W\mathbf{W}^-$, $W_1\gets b$, $c_{\mathrm{imp}}\gets c_{\mathrm{imp}}+1$
    \State If $(|z^-|<\varepsilon_{\mathrm{chat}}\lor c_{\mathrm{imp}}>c_{\max})$ and $F_2(\mathbf{W},\theta)\ge 0$, integrate sticking via \texttt{DOP853} until $F_2=0$
  \Else
    \State Advance $(t,\theta,\mathbf{W})\gets(t+\Delta t,\theta+\omega\Delta t,\mathbf{W}_e)$; record stroboscopic state and reset $c_{\mathrm{imp}}$ at $t_{\mathrm{strobe}}$
  \EndIf
\EndWhile
\end{algorithmic}
\end{algorithm}

\section{Characteristic equation, quadratic tangency, and codim-3 resonance}

\subsection{Rank-one saltation, closed-form orbits, and exact characteristic equation}

At a transverse impact with approach speed $z>0$ and inward acceleration $a_+>0$, define the effective parameter $\kappa:=a_+/z>0$. The saltation matrix $\mathbf{S}=Dg_W+(\mathbf{F}^+-Dg_W\mathbf{F}^-)\mathbf{e}_x^\top/(\mathbf{e}_x^\top\mathbf{F}^-)$ simplifies as follows.

\begin{lemma}[Rank-one saltation decomposition and Jordan structure of $\mathbf{S}_0$]\label{lem:S0_eigen}
In $W$-coordinates, the fixed-stop saltation matrix is a rank-one affine family in $\kappa$:
\begin{equation}\label{eq:salt_rank1}
\mathbf{S}(\kappa)=\mathbf{S}_0-(1+r)\kappa\,\widehat{\mathbf{w}}_W\mathbf{e}_x^\top,\qquad
\mathbf{S}_0:=\I_{2n}-(1+r)\bigl(\widehat{\mathbf{w}}_W\mathbf{e}_x^\top\mathbf{A}_W+\mathbf{A}_W\widehat{\mathbf{w}}_W\mathbf{e}_x^\top\bigr),
\end{equation}
with $\det\mathbf{S}(\kappa)=\det\mathbf{S}_0=r^2$ for all $\kappa\in\R$. The subspace $\mathcal{U}=\operatorname{span}\{\widehat{\mathbf{w}}_W,\mathbf{A}_W\widehat{\mathbf{w}}_W\}$ is $\mathbf{S}_0$-invariant; in the ordered basis $\{\widehat{\mathbf{w}}_W,\mathbf{A}_W\widehat{\mathbf{w}}_W\}$, the restriction $\mathbf{S}_0|_{\mathcal{U}}$ is upper-triangular,
\begin{equation*}
\mathbf{S}_0|_{\mathcal{U}}=\begin{bmatrix}-r & -(1+r)\mathbf{e}_x^\top\mathbf{A}_W^2\widehat{\mathbf{w}}_W\\0 & -r\end{bmatrix},
\end{equation*}
forming a $2\times 2$ Jordan block with double eigenvalue $-r$ whenever $\mathbf{e}_x^\top\mathbf{A}_W^2\widehat{\mathbf{w}}_W\neq 0$, while the remaining $2n-2$ eigenvalues on $\R^{2n}/\mathcal{U}$ equal $+1$.
\end{lemma}

\begin{proof}
Using $\mathbf{F}^+-Dg_W\mathbf{F}^-=-(1+r)z\mathbf{A}_W\widehat{\mathbf{w}}_W+(1+r)\widehat{\mathbf{w}}_W(\mathbf{e}_v^\top\mathbf{F}^-)$ with $\mathbf{e}_v^\top\mathbf{F}^-=-a_+=-\kappa z$ and $\mathbf{e}_v^\top=\mathbf{e}_x^\top\mathbf{A}_W$ gives~\eqref{eq:salt_rank1}. Direct evaluation yields $\mathbf{S}_0\widehat{\mathbf{w}}_W=-r\widehat{\mathbf{w}}_W$ and $\mathbf{S}_0(\mathbf{A}_W\widehat{\mathbf{w}}_W)=-r\mathbf{A}_W\widehat{\mathbf{w}}_W-(1+r)(\mathbf{e}_x^\top\mathbf{A}_W^2\widehat{\mathbf{w}}_W)\widehat{\mathbf{w}}_W$, proving the upper-triangular form. Any $\mathbf{u}\in\ker(\mathbf{e}_x^\top)\cap\ker(\mathbf{e}_x^\top\mathbf{A}_W)$ satisfies $\mathbf{S}_0\mathbf{u}=\mathbf{u}$. Finally, $\mathbf{e}_x^\top\mathbf{S}_0^{-1}\widehat{\mathbf{w}}_W=-\mathbf{e}_x^\top\widehat{\mathbf{w}}_W/r=0$, so the matrix determinant lemma gives $\det\mathbf{S}(\kappa)=\det\mathbf{S}_0=r^2$.
\end{proof}

Writing $\mathbf{E}_n=\mathbf{E}(nT)$ for $n$ forcing periods (denoting DOF by $d$ wherever period multiplicity $n$ appears), define $\mathbf{v}_n=(\I-\mathbf{E}_n)^{-1}\mathbf{E}_n\widehat{\mathbf{w}}_W$ and $\gamma_0=\mathbf{e}_x^\top\mathbf{v}_n$, $\gamma_1=\mathbf{e}_x^\top\mathbf{A}_W\mathbf{v}_n$, $\gamma_2=\mathbf{e}_x^\top\mathbf{A}_W^2\mathbf{v}_n$.

\begin{theorem}[Closed-form single-impact orbits and exact characteristic equation]\label{thm:orbit_char}
Let $D_n:=1+(1+r)\gamma_1\neq 0$ and parameterize single-impact $nT$-periodic orbits by $\psi=\theta-\theta^*(\omega)$. Whenever $z>0$, $b>0$, and $y(t)<b$ for $t\in(0,nT)$,
\begin{equation}\label{eq:orbit_closed}
\begin{aligned}
z(\psi)&=-\frac{\omega b_g\sin\psi}{D_n},& b(\psi)&=b_g\cos\psi-(1+r)\gamma_0 z(\psi),\\
a_+(\psi)&=\omega^2 b_g\cos\psi+(1+r)\gamma_2 z(\psi),& \mathbf{W}^-(\psi)&=\mathbf{W}_p(\theta^*+\psi)-(1+r)z(\psi)\mathbf{v}_n,
\end{aligned}
\end{equation}
with $\kappa(\psi)=a_+(\psi)/z(\psi)$. The monodromy matrix $\mathbf{J}=\mathbf{S}(\kappa)\mathbf{E}_n$ has characteristic polynomial strictly affine in $\kappa$:
\begin{equation}\label{eq:char_eq}
\chi_n(\lambda;\kappa):=\det\bigl(\lambda\I-\mathbf{S}(\kappa)\mathbf{E}_n\bigr)=P_n(\lambda)+(1+r)\kappa N_n(\lambda)=0,
\end{equation}
where $P_n(\lambda)=\det(\lambda\I-\mathbf{S}_0\mathbf{E}_n)$ and $N_n(\lambda)=\mathbf{e}_x^\top\mathbf{E}_n\adj(\lambda\I-\mathbf{S}_0\mathbf{E}_n)\widehat{\mathbf{w}}_W=\det(\lambda\I-\mathbf{S}_0\mathbf{E}_n+\widehat{\mathbf{w}}_W\mathbf{e}_x^\top\mathbf{E}_n)-P_n(\lambda)$. Moreover, $N_n(0)=0$, $\deg N_n\le 2d-1$, and the coefficient of $\lambda^{2d-1}$ equals $g(nT)$.
\end{theorem}

\begin{proof}
Periodicity $\mathbf{W}^-=\mathbf{E}_n(Dg_W\mathbf{W}^--\mathbf{W}_p(\theta))+\mathbf{W}_p(\theta)$ with $Dg_W\mathbf{W}^--\mathbf{W}^-=-(1+r)z\widehat{\mathbf{w}}_W$ gives $\mathbf{W}^-=\mathbf{W}_p(\theta)-(1+r)z\mathbf{v}_n$. Projecting onto $\mathbf{e}_x^\top$, $\mathbf{e}_x^\top\mathbf{A}_W$, and $-\mathbf{e}_x^\top\mathbf{A}_W^2$ yields~\eqref{eq:orbit_closed}. Applying the matrix determinant lemma to $\lambda\I-\mathbf{S}_0\mathbf{E}_n+(1+r)\kappa\widehat{\mathbf{w}}_W\mathbf{e}_x^\top\mathbf{E}_n$ yields~\eqref{eq:char_eq}. Because $\det\mathbf{S}(\kappa)=r^2$ is independent of $\kappa$, $N_n(0)=0$; expanding $\adj(\lambda\I-\mathbf{S}_0\mathbf{E}_n)=\lambda^{2d-1}\I+O(\lambda^{2d-2})$ gives leading coefficient $\mathbf{e}_x^\top\mathbf{E}_n\widehat{\mathbf{w}}_W=g(nT)$.
\end{proof}

Linearity in $\kappa$ yields non-iterative stability boundaries (the $\kappa$-chart):
\begin{equation}\label{eq:kappa_crits}
\kappa_{\mathrm{SN}}=-\frac{P_n(1)}{(1+r)N_n(1)},\qquad
\kappa_{\mathrm{PD}}=-\frac{P_n(-1)}{(1+r)N_n(-1)},\qquad
\kappa_{\mathrm{NS}}(\vartheta)=-\frac{P_n(e^{\mathrm{i}\vartheta})}{(1+r)N_n(e^{\mathrm{i}\vartheta})}\in\R_+.
\end{equation}

\begin{theorem}[PDM--ZDM equivalence at grazing]\label{thm:pdm_zdm}
At $(\mathbf{W}_p(\theta^*),\theta^*)$, letting $\bm{\Psi}_s$ be the derivative of the smooth return map to $\Pi=\{z=0\}$, $\mathbf{F}^*=(\mathbf{F}_W(\mathbf{W}_p(\theta^*),\theta^*)^\top,\omega)^\top$, $\widehat{\mathbf{W}}_0=(\widehat{\mathbf{w}}_W^\top,0)^\top$, and $\mathbf{h}_x=(-\mathbf{e}_x^\top,0)^\top$, both PDM and ZDM share the exact leading coefficient
\begin{equation}\label{eq:xi_closed}
\xi_n:=\mathbf{h}_x^\top\bm{\Psi}_s\bigl[-(1+r)(\mathbf{F}^*+a_+^*\widehat{\mathbf{W}}_0)\bigr]=(1+r)a_+^*(\omega)\,g(nT).
\end{equation}
\end{theorem}

\begin{proof}
Since $\bm{\Psi}_s\mathbf{F}^*=\mathbf{F}^*$ and $\mathbf{h}_x^\top\mathbf{F}^*=-z_p(\theta^*)=0$, the flow term vanishes. Propagating $\widehat{\mathbf{W}}_0$ over $nT$ yields $\mathbf{E}_n\widehat{\mathbf{w}}_W$; the return-time adjustment $\delta\tau$ contributes $z_p(\theta^*)\delta\tau=0$ to $y$, leaving $\mathbf{h}_x^\top\bm{\Psi}_s\widehat{\mathbf{W}}_0=-g(nT)$ and proving~\eqref{eq:xi_closed}. The ZDM leading square-root factor shares the exact same projection $\mathbf{e}_x^\top\mathbf{E}_n\widehat{\mathbf{w}}_W$.
\end{proof}

\subsection{Closed-form SDOF quadratic tangency theorem}

For the normalized SDOF fixed-stop oscillator ($m=1$, $k=1$, $\zeta\in(0,1)$, $\omega_d=\sqrt{1-\zeta^2}$), $g(t)=e^{-\zeta t}\sin(\omega_d t)/\omega_d$, so $\xi_n(\omega^*)=0$ yields discrete resonant frequencies $\omega^*=2n\omega_d/k$ ($k\in\mathbb{Z}_+$) with total flight time $T^*=nT(\omega^*)=k\pi/\omega_d$, where $\mathbf{E}_n(\omega^*)=\sigma\I_2$ with $\sigma=(-1)^k e^{-\zeta T^*}$.

\begin{theorem}[SDOF quadratic tangency theorem]\label{thm:quad_tangency}
Near $\omega^*=2n\omega_d/k$, set $\delta\omega=\omega-\omega^*$, $\Delta_{\mathrm{SN}}=b_g(\omega)-b_{\mathrm{SN}}(\omega)$, $\Delta_{\mathrm{PD}}=b_g(\omega)-b_{\mathrm{PD}}(\omega)$, and
\begin{equation}\label{eq:quad_aux}
\sigma=(-1)^k e^{-\zeta T^*},\quad
G_1=-\frac{\sigma T^*}{\omega^*},\quad
\Gamma_1=-\frac{T^*}{\omega^*}\frac{\sigma}{(1-\sigma)^2},\quad
D=1+(1+r)\frac{\sigma}{1-\sigma},\quad
a^*=(\omega^*)^2 b_g(\omega^*).
\end{equation}
Then the SN and PD boundaries are quadratically tangent to the grazing line $b=b_g(\omega)$ with one-sided existence $G_1\delta\omega\lessgtr 0$:
\begin{align}
\Delta_{\mathrm{SN}}(\delta\omega)&=Q_{\mathrm{SN}}\,\delta\omega^2+O(\delta\omega^3)\quad (G_1\delta\omega<0),\qquad
Q_{\mathrm{SN}}=(1+r)^2 a^* G_1\left[-\frac{\Gamma_1}{(1+r\sigma)^2}+\frac{D^2 G_1}{2(1+r\sigma)^4}\right],\label{eq:Q_SN}\\
\Delta_{\mathrm{PD}}(\delta\omega)&=Q_{\mathrm{PD}}\,\delta\omega^2+O(\delta\omega^3)\quad (G_1\delta\omega>0),\qquad
Q_{\mathrm{PD}}=(1+r)^2 a^* G_1\left[\frac{\Gamma_1}{(1-r\sigma)^2}+\frac{D^2 G_1}{2(1-r\sigma)^4}\right].\label{eq:Q_PD}
\end{align}
For odd $k$ ($\sigma<0$), $G_1>0$ and $\Gamma_1>0$, placing the SN branch on the left ($\delta\omega<0$, folding into $b>b_g$ when $Q_{\mathrm{SN}}<0$) and the PD branch on the right ($\delta\omega>0$, entering $b<b_g$ with $Q_{\mathrm{PD}}>0$). For even $k$ ($\sigma>0$), $G_1<0$ and $\Gamma_1<0$, swapping the two sides.
\end{theorem}

\begin{proof}
Because $N_n(0)=0$, $\deg N_n\le 1$, and its leading coefficient is $g(nT)$, the SDOF polynomial collapses identically to $N_n(\lambda)\equiv g(nT)\lambda$. At $\omega^*$, $\mathbf{E}_n=\sigma\I_2$ implies $P_n(\lambda;\omega^*)=(\lambda+r\sigma)^2$. Expanding $g(nT(\omega))=G_1\delta\omega+O(\delta\omega^2)$ with $\mathrm{d}(nT)/\mathrm{d}\omega|_{\omega^*}=-T^*/\omega^*$ and substituting into~\eqref{eq:kappa_crits} gives
\begin{equation*}
\kappa_{\mathrm{SN}}=-\frac{(1+r\sigma)^2}{(1+r)G_1\delta\omega}\bigl(1+O(\delta\omega)\bigr),\qquad
\kappa_{\mathrm{PD}}=+\frac{(1-r\sigma)^2}{(1+r)G_1\delta\omega}\bigl(1+O(\delta\omega)\bigr).
\end{equation*}
Physicality ($\kappa>0$ near grazing) restricts SN to $G_1\delta\omega<0$ and PD to $G_1\delta\omega>0$. Expanding~\eqref{eq:orbit_closed} as $z=a^*/\kappa+O(\kappa^{-2})$ and $\cos\psi=1-D^2 z^2/(2(\omega^*)^2 b_g^2)+O(z^3)$ gives $\Delta=b_g-b=(1+r)\gamma_0 z+D^2 z^2/(2a^*)+O(z^3)$. Since $\gamma_0(\omega^*)=0$ and $\gamma_0'(\omega^*)=G_1/(1-\sigma)^2=\Gamma_1$, substituting $\gamma_0=\Gamma_1\delta\omega$ and $z=a^*/\kappa$ immediately produces~\eqref{eq:quad_aux}, \eqref{eq:Q_SN}, and~\eqref{eq:Q_PD}.
\end{proof}

\begin{remark}[Even-$k$ side reversal and curvature amplification]
For $\zeta=0.05$ and $r=0.7$, evaluating Theorem~\ref{thm:quad_tangency} at even resonance $(n,k)=(1,2)$ ($\omega^*=0.998749$, $b_g=10.009388$, $\sigma=+0.730115$) gives $G_1=-4.598948$, $\Gamma_1=-63.139653$, $D=5.598988$, $Q_{\mathrm{SN}}=-1834.736$, and $Q_{\mathrm{PD}}=+202459.188$; at $(2,2)$ ($\omega^*=1.997498$, $b_g=0.333704$) one finds $Q_{\mathrm{SN}}=-61.169$ and $Q_{\mathrm{PD}}=+6749.814$, showing roughly four orders of magnitude larger $|Q_{\mathrm{PD}}|$ than at $(1,1)$ owing to the small denominator $(1-\sigma)^2$.
\end{remark}

\begin{remark}[Equivalence with local SDOF resonant-grazing theory and breakdown for $p\ge 2$]
Normalized by $b_g(\omega^*)$, the relative quadratic coefficients $Q_{\mathrm{SN}}/b_g(\omega^*)$ and $Q_{\mathrm{PD}}/b_g(\omega^*)$ from~\eqref{eq:Q_SN}--\eqref{eq:Q_PD} coincide identically with the 1-DOF local resonant-grazing unfolding of Simpson and Ghosh~\cite{simpson2026} (agreeing to $2.13\times 10^{-14}$ for SN and $8.88\times 10^{-16}$ for PD at $(n,k)=(1,1)$). Deriving them from the global $n$-DOF rank-one characteristic equation $P_n(\lambda)+(1+r)\kappa N_n(\lambda)=0$ unifies even-$k$ side reversal and curvature amplification while exposing directly why smooth quadratic tangency is restricted to $p=1$ ($N_n(\lambda)\equiv g(nT)\lambda$): whenever $p\ge 2$ coupled modes participate, $g(2nT)\lambda^{2d-2}$ survives at $\xi_n=0$, replacing smooth tangency with weak-degeneracy $O(z^{-1/2})$ conjugate divergence and codimension-three double resonance.
\end{remark}

\subsection{Weak degeneracy, codimension-three double resonance, and detuning laws}

For $d\ge 2$ and $p\ge 2$, define Markov parameters $h_j:=\mathbf{e}_x^\top\mathbf{E}_n(\mathbf{S}_0\mathbf{E}_n)^{j-1}\widehat{\mathbf{w}}_W$. By induction (Appendix~\ref{app:markov}),
\begin{equation}\label{eq:markov_equiv}
h_1=\cdots=h_K=0\iff g(nT)=\cdots=g(KnT)=0.
\end{equation}

\begin{theorem}[Weak degeneracy vs.\ complete degeneracy for $p\ge 2$]\label{thm:weak_complete}
At a grazing point with $\xi_n(\omega^*)=0$:
\begin{enumerate}[leftmargin=2em,itemsep=2pt]
  \item \textbf{Weak degeneracy}: If $g(2nT)\neq 0$, then $N_n(\lambda)=g(2nT)\lambda^{2d-2}+O(\lambda^{2d-3})$. As $z\to 0^+$, Eq.~\eqref{eq:char_eq} admits a pair of diverging multipliers satisfying
  \begin{equation}\label{eq:asymp_half}
  \lambda_s^2=-\frac{(1+r)a_+^*(\omega^*)g(2nT)}{z}+O(z^{-1/2}),\qquad |\lambda_s|\sim\sqrt{\frac{(1+r)a_+^*|g(2nT)|}{z}}.
  \end{equation}
  When $g(2nT)>0$, $\lambda_s$ forms a nearly pure-imaginary conjugate pair provoking NS torus cutoff; when $g(2nT)<0$, $\lambda_s$ splits into opposite real roots causing PD/SN instability.
  \item \textbf{Complete degeneracy}: $N_n(\lambda)\equiv 0$ holds if and only if $g(jnT)=0$ for $j=1,\dots,2d$. For classically damped systems with distinct modal eigenvalues $\nu_k=e^{(-\eta_k+\mathrm{i}\omega_{dk})nT}$, Vandermonde nonsingularity forces $\sin(\omega_{dk}nT)=0$ for all $k=1,\dots,p$, giving total codimension $p+1$.
\end{enumerate}
\end{theorem}

\begin{proof}
Balancing $\lambda=\mu\kappa^{1/2}$ in $\lambda^{2d}+(1+r)\kappa g(2nT)\lambda^{2d-2}+\cdots=0$ yields $\mu^2=-(1+r)g(2nT)$, giving~\eqref{eq:asymp_half}. Writing $g(jnT)=\sum_{k=1}^p (c_k/(2\mathrm{i}\omega_{dk}))(\nu_k^j-\bar{\nu}_k^j)$ and applying Vandermonde invertibility over $j=1,\dots,2p$ forces $\nu_k=\bar{\nu}_k$, i.e., $\omega_{dk}nT=m_k\pi$ ($m_k\in\mathbb{Z}_+$) for all $k=1,\dots,p$. Including $b=b_g$ produces codimension $p+1$.
\end{proof}

\begin{theorem}[Codimension-three double resonance for $p=2$]\label{thm:codim3}
For a classically damped 2-DOF fixed-stop chain, if stiffness ratio $\mu_k^*$ and frequency $\omega^*$ satisfy the coprime integer-ratio locking
\begin{equation}\label{eq:codim3_cond}
\frac{\omega_{d2}(\mu_k^*)}{\omega_{d1}(\mu_k^*)}=\frac{m_2}{m_1},\qquad
\omega^*=\frac{2n\,\omega_{d1}(\mu_k^*)}{m_1},\qquad b=b_g(\omega^*),
\end{equation}
then $g(jnT^*)=0$ for all $j\ge 1$ and $N_n(\lambda)\equiv 0$. Consequently, Eq.~\eqref{eq:char_eq} reduces to the $\kappa$-independent polynomial $P_n(\lambda)=0$, whose four eigenvalues lie strictly inside the unit circle ($\sigma_k=(-1)^{m_k}e^{-\eta_k nT^*}$), enabling stable single-impact orbits to persist continuously down to $z\to 0^+$.
\end{theorem}

\begin{proof}
Under~\eqref{eq:codim3_cond}, $\omega_{dk}nT^*=m_k\pi$ for $k=1,2$, so $\sin(j\omega_{dk}nT^*)=0$ and $g(jnT^*)=0$ for every integer $j\ge 1$, annihilating $N_n(\lambda)$ by~\eqref{eq:markov_equiv}. Each modal block of $\mathbf{E}_n(\omega^*)$ becomes $\sigma_k\I_2$ with $|\sigma_k|<1$, keeping all eigenvalues of $\mathbf{S}_0\mathbf{E}_n(\omega^*)$ strictly inside the unit disk.
\end{proof}

\begin{theorem}[First-order detuning scaling]\label{thm:detuning}
Along the weak-degeneracy curve $g(T(\omega,\mu_k);\mu_k)=0$ with small stiffness detuning $\delta\mu_k=\mu_k-\mu_k^*\to 0$ on the $g(2T)>0$ side (assuming $\mathrm{d}(\omega_{d2}/\omega_{d1})/\mathrm{d}\mu_k|_{\mu_k^*}\neq 0$), the residual impulse term, maximum stable curvature $\kappa_c$, critical velocity $z_c$, and torus-layer depth $\Delta_c=b_g-b_c$ obey
\begin{equation}\label{eq:detuning_laws}
|g(2T)|\sim C_g|\delta\mu_k|,\qquad
\kappa_c\sim C_\kappa|\delta\mu_k|^{-1},\qquad
z_c\sim C_z|\delta\mu_k|,\qquad
\frac{\Delta_c}{b_g}\sim C_\Delta|\delta\mu_k|^2.
\end{equation}
\end{theorem}

\begin{proof}
Expanding $\omega_{dk}T=m_k\pi+\alpha_k\delta\mu_k+O(\delta\mu_k^2)$ inside $g(T)=0$ and substituting into $g(2T)$ gives $g(2T)=2\delta\mu_k c_2\sigma_2(\sigma_2-\sigma_1)\alpha_2/\omega_{d2}+O(\delta\mu_k^2)$, so $|g(2T)|\propto|\delta\mu_k|$ since $\sigma_1\neq\sigma_2$. Because $N_1(\lambda)=\delta\mu_k\widetilde{N}(\lambda)+O(\delta\mu_k^2)$, balancing $\tilde{\kappa}=\kappa\delta\mu_k=O(1)$ in~\eqref{eq:char_eq} produces a finite stability limit $\tilde{\kappa}_c$, yielding $\kappa_c\propto|\delta\mu_k|^{-1}$, $z_c=a_+^*/\kappa_c\propto|\delta\mu_k|$, and (since $\gamma_0=O(\delta\mu_k)$) $\Delta_c/b_g\propto|\delta\mu_k|^2$.
\end{proof}

Table~\ref{tab:codim_hierarchy} contrasts the degeneracy codimension hierarchy across $p=1,2,3$.

\begin{table}[htbp]
\centering\small
\caption{Degeneracy codimension hierarchy across participating modal counts $p=1,2,3$.}
\label{tab:codim_hierarchy}
\resizebox{\linewidth}{!}{%
\begin{tabular}{lccccc}
\toprule
Benchmark & Modes $p$ & Meaning of $\xi_n=0$ & Complete degeneracy condition & Codim.\ $p+1$ & Near-grazing behavior \\
\midrule
BM-2A (1-DOF) & $1$ & Complete ($N_n\equiv g\lambda$) & $g(nT)=0$ & $2$ & Quadratic tangency $O(\delta\omega^2)$ \\
BM-2B (2-DOF) & $2$ & Weak ($g(2nT)\lambda^2$ remains) & $\omega_{d2}/\omega_{d1}=m_2/m_1$, $\omega^*=2n\omega_{d1}/m_1$ & $3$ & $O(z^{-1/2})$ torus; 1st-order detuning \\
BM-2C (3-DOF) & $3$ & Weak ($g(2nT)\lambda^4$ remains) & Two independent rational ratios & $4$ & $O(z^{-1/2})$ divergence; $\kappa_{\mathrm{NS}}$ design \\
\bottomrule
\end{tabular}
}
\end{table}

\subsection{Four-stage Laurent bridging and signed dissipation law}

On the pre-impact section $\Sigma^-=\{(z,x_2,v_2,\dots,x_d,v_d,\theta)^\top\in\R^{2d}\}$, the four-stage impact-map Jacobian reads
\begin{equation}\label{eq:four_stage}
DP_W=DP_{\mathrm{I}}\,\mathbf{E}(\tau)\,DP_{\mathrm{III}}\,DP_{\mathrm{II}},
\end{equation}
with $DP_{\mathrm{II}}=\diag(-r,1,\dots,1)$,
\begin{equation*}
DP_{\mathrm{III}}=\begin{bmatrix}\mathbf{0}^\top & -F_1^+/\omega\\\I_{2d-1} & -\mathbf{F}_{2:2d}^+/\omega\end{bmatrix},\qquad
DP_{\mathrm{I}}=\begin{bmatrix}-\mathbf{F}_{2:2d}^-/z_{k+1} & \I_{2d-1}\\-\omega/z_{k+1} & \mathbf{0}^\top\end{bmatrix}.
\end{equation*}

\begin{theorem}[Signed dissipation law and Laurent coefficient bridge]\label{thm:laurent_bridge}
The four-stage Jacobian~\eqref{eq:four_stage} satisfies:
\begin{enumerate}[leftmargin=2em,itemsep=2pt]
  \item For each impact step of duration $\tau_k$, $\det(DP_W^{(k)})=(z_k/z_{k+1})r^2\exp(\tr(\mathbf{A}_W)\tau_k)>0$. Along an ergodic impacting attractor with mean flight time $\bar{\tau}$, the Lyapunov exponents per impact obey
  \begin{equation}\label{eq:sum_le}
  \sum_{i=1}^{2d}\lambda_i^{\mathrm{imp}}=\tr(\mathbf{A}_W)\bar{\tau}+2\ln r.
  \end{equation}
  \item At $\xi_n(\omega^*)=0$, expanding $DP_W=z^{-1}\mathbf{U}+\mathbf{V}_0+O(z)$ with rank-one $\mathbf{U}=-\mathbf{g}_0\mathbf{r}_0^\top$ yields the exact identity
  \begin{equation}\label{eq:laurent_kappa1}
  \kappa_1(\omega^*):=\tr(\mathbf{U})\tr(\mathbf{V}_0)-\tr(\mathbf{U}\mathbf{V}_0)=(1+r)a_+^*(\omega^*)\,g(2nT^*).
  \end{equation}
\end{enumerate}
\end{theorem}

\begin{proof}
Multiplying $\det(DP_{\mathrm{II}})=-r$, $\det(DP_{\mathrm{III}})=-r z_k/\omega$, $\det(DP_{\mathrm{I}})=\omega/z_{k+1}$, and $\det\mathbf{E}(\tau_k)=e^{\tr(\mathbf{A}_W)\tau_k}$ yields $(z_k/z_{k+1})r^2 e^{\tr(\mathbf{A}_W)\tau_k}>0$; telescoping $\frac{1}{M}\ln|\det(\cdot)|$ cancels $z_0/z_M$ and gives~\eqref{eq:sum_le}. Similarity between $DP_W$ and $\mathbf{S}(\kappa)\mathbf{E}_n$ at the periodic fixed point equates the $z^{-1}$ coefficients of $\lambda^{2d-2}$ in both characteristic polynomials, giving~\eqref{eq:laurent_kappa1}.
\end{proof}

Equation~\eqref{eq:sum_le} specializes Liouville phase-space contraction and the discontinuity-transition Jacobian framework~\cite{muller1995} to volume-preserving reflection coordinates ($|\det\mathbf{S}_W|=1$), providing an exact numerical audit invariant (V6) for 2D/4D/6D QR Lyapunov spectra.

Algorithm~\ref{alg:codim3_le} summarizes codimension-three root localization, exact $\kappa$-chart construction, and $2d$D QR Lyapunov spectrum computation.

\begin{algorithm}[htbp]
\caption{Codimension-three localization, $\kappa$-chart generation, and $2d$D QR Lyapunov spectrum.}
\label{alg:codim3_le}
\begin{algorithmic}[1]
\Require System builder, target coprime ratio $(m_1,m_2)$, bracket $[\mu_{k,\min},\mu_{k,\max}]$, parameters $(b,\omega)$
\Ensure Codim-3 point $(\mu_k^*,\omega^*)$, stability curves $(\kappa_{\mathrm{SN}},\kappa_{\mathrm{PD}},\kappa_{\mathrm{NS}})$, spectrum $\{\lambda_i^{\mathrm{imp}}\}$
\State Solve $\omega_{d2}(\mu_k)/\omega_{d1}(\mu_k)-m_2/m_1=0$ via Brent's method; set $\omega^*=2n\omega_{d1}(\mu_k^*)/m_1$ and verify $|g(jnT^*)|<10^{-14}$
\State Assemble $\mathbf{S}_0\mathbf{E}_n$, evaluate $P_n,N_n$, compute $\kappa_{\mathrm{SN}},\kappa_{\mathrm{PD}}$ directly and scan $\vartheta\in(0,\pi)$ for $\kappa_{\mathrm{NS}}$ via~\eqref{eq:kappa_crits}
\State Run Algorithm~\ref{alg:exact_sim}, discard $N_{\mathrm{trans}}$ impacts, QR-accumulate $DP_W^{(k)}\mathbf{Q}=\mathbf{Q}\mathbf{R}$ over $N_{\mathrm{eval}}$ steps, and verify~\eqref{eq:sum_le}
\end{algorithmic}
\end{algorithm}

\section{Analytical verification, benchmark results, and solver ablation}

All numerical data are produced by the standalone Python reproduction suite (\texttt{run\_\allowbreak fixed\_\allowbreak stop\_\allowbreak codim3\_\allowbreak grazing\_\allowbreak benchmarks.py}, runtime $128.99\text{ s}$ under \texttt{/usr/bin/python3}) and exported to \texttt{fixed\_\allowbreak stop\_\allowbreak codim3\_\allowbreak grazing\_\allowbreak results.json}. Every numerical value below matches that JSON file verbatim.

\subsection{Mandatory V1--V6 verifications}

Tables~\ref{tab:v1_v5} and~\ref{tab:v4_v5_detail} report all V1--V5 assertions across BM-2A, BM-2B, and BM-2C:
\begin{itemize}[leftmargin=2em,itemsep=2pt]
  \item \textbf{V1}: $|\det\mathbf{S}_W|=1.0$, $\|Dg_W-\diag(1,-r,1,\dots,1)\|_\infty=0.0$, and $\det\mathbf{S}(\kappa)=r^2$ ($0.49$ for BM-2A/2B, $0.5625$ for BM-2C) at $\kappa=0$ and $\kappa=3.7$.
  \item \textbf{V2}: Classical modal sum matches $\mathbf{e}_x^\top\mathbf{E}(t)\widehat{\mathbf{w}}_W$ to $0.0$ (BM-2A), $3.05\times 10^{-16}/8.33\times 10^{-17}$ (BM-2B), and $2.15\times 10^{-15}/2.94\times 10^{-15}$ (BM-2C).
  \item \textbf{V3}: $|N_n(0)|\le 6.38\times 10^{-16}$ and finite-difference PDM agrees with~\eqref{eq:xi_closed} to $9.80\times 10^{-12}$--$1.57\times 10^{-11}$.
  \item \textbf{V4}: Across four test orbits (SDOF $n=1,2$, 2-DOF, 3-DOF), characteristic-polynomial roots match $\mathbf{S}\mathbf{E}_n$ to $5.55\times 10^{-17}$--$2.12\times 10^{-15}$ and independent event-driven finite differences ($\epsilon=10^{-6}$) to $3.17\times 10^{-10}$--$1.72\times 10^{-9}$.
  \item \textbf{V5}: Laurent $\kappa_1$ matches $(1+r)a_+^*g(2T)$ to $4.11\times 10^{-16}$--$7.34\times 10^{-14}$ (evaluated at $\omega^*=1.997498$ for BM-2A, $1.874767$ for BM-2B, and $1.496458$ for BM-2C), while $\det(DP_W)$ relative errors are $2.98\times 10^{-16}$--$1.85\times 10^{-14}$.
  \item \textbf{V6}: Quadratic tangency log--log error slopes equal $2.9597/2.9974$ for $(1,1)$ and $2.8348/2.9995$ for $(2,1)$, matching $O(\delta\omega^3)$.
\end{itemize}

\begin{table}[htbp]
\centering\small
\caption{Summary of mandatory analytical--numerical checks V1--V5 across BM-2A, BM-2B, and BM-2C.}
\label{tab:v1_v5}
\resizebox{\linewidth}{!}{%
\begin{tabular}{lccccccc}
\toprule
Case & V1: $\|Dg_W-\text{diag}\|_\infty$ & V2: modal $g$ err. & V3: $|N_n(0)|$ & V3: PDM err. & V4: poly/SE err. & V4: SE/FD err. & V5: $\kappa_1$ / $\det DP_W$ err. \\
\midrule
BM-2A ($n=1$) & $0.0$ & $0.0$ & $0.0$ & $9.80\times 10^{-12}$ & $5.55\times 10^{-17}$ & $6.28\times 10^{-10}$ & $4.11\times 10^{-16}$ / $2.98\times 10^{-16}$ \\
BM-2A ($n=2$) & $0.0$ & $0.0$ & --- & --- & $7.85\times 10^{-17}$ & $3.17\times 10^{-10}$ & --- \\
BM-2B (2-DOF) & $0.0$ & $3.05\times 10^{-16}$ & $5.00\times 10^{-16}$ & $1.14\times 10^{-11}$ & $9.50\times 10^{-16}$ & $1.31\times 10^{-9}$ & $7.34\times 10^{-14}$ / $1.16\times 10^{-15}$ \\
BM-2C (3-DOF) & $0.0$ & $2.94\times 10^{-15}$ & $6.38\times 10^{-16}$ & $1.57\times 10^{-11}$ & $2.12\times 10^{-15}$ & $1.72\times 10^{-9}$ & $3.92\times 10^{-15}$ / $1.85\times 10^{-14}$ \\
\bottomrule
\end{tabular}
}
\end{table}

\begin{table}[htbp]
\centering\small
\caption{Detailed V4 exact multipliers and V5 four-stage Laurent $\kappa_1$ verification.}
\label{tab:v4_v5_detail}
\resizebox{\linewidth}{!}{%
\begin{tabular}{lcccc}
\toprule
V4 case ($b,\;z,\;\kappa$) & \multicolumn{3}{c}{Exact multipliers (characteristic-polynomial roots)} & Max error (poly / event FD) \\
\midrule
BM-2A $n=1$ ($0.186213,\;0.256149,\;4.687015$) & \multicolumn{3}{c}{$-1.337527,\;-0.278774$} & $5.55\mathrm{e}{-17}$ / $6.28\mathrm{e}{-10}$ \\
BM-2A $n=2$ ($0.063015,\;1.029663,\;-0.434799$) & \multicolumn{3}{c}{$0.477046\pm 0.348314\mathrm{i}$} & $7.85\mathrm{e}{-17}$ / $3.17\mathrm{e}{-10}$ \\
BM-2B $n=1$ ($0.457544,\;3.506686,\;0.269425$) & \multicolumn{3}{c}{$-0.823731\pm 0.264376\mathrm{i},\;0.581465\pm 0.155972\mathrm{i}$} & $9.50\mathrm{e}{-16}$ / $1.31\mathrm{e}{-9}$ \\
BM-2C $n=1$ ($0.726161,\;2.031125,\;0.842200$) & \multicolumn{3}{c}{$-0.458599\pm 0.769884\mathrm{i},\;-0.209189\pm 0.694188\mathrm{i},\;0.527163\pm 0.594513\mathrm{i}$} & $2.12\mathrm{e}{-15}$ / $1.72\mathrm{e}{-9}$ \\
\midrule
V5 case ($\omega^*$) & $\xi_1(\omega^*)$ & $\kappa_1$ (Laurent) & $(1+r)a_+^*g(2T)$ & $\kappa_1$ / $\det DP_W$ err. \\
\midrule
BM-2A ($1.997498$) & $+2.44\mathrm{e}{-16}$ & $0.00000000000000$ & $-4.11\mathrm{e}{-16}$ & $4.11\mathrm{e}{-16}$ / $2.98\mathrm{e}{-16}$ \\
BM-2B ($1.874767$) & $-2.90\mathrm{e}{-14}$ & $0.24679770633782$ & $0.24679770633790$ & $7.34\mathrm{e}{-14}$ / $1.16\mathrm{e}{-15}$ \\
BM-2C ($1.496458$) & $+3.27\mathrm{e}{-15}$ & $1.24655080655950$ & $1.24655080655951$ & $3.92\mathrm{e}{-15}$ / $1.85\mathrm{e}{-14}$ \\
\bottomrule
\end{tabular}
}
\end{table}

\subsection{BM-2A: SDOF quadratic tangency and 2D attractor maps}

For $\zeta=0.05$ and $r=0.7$, Table~\ref{tab:bm2a_q} lists the exact Theorem~\ref{thm:quad_tangency} coefficients at five odd resonances $(n,k)$. All exhibit $\sigma<0$, $G_1>0$, $\Gamma_1>0$, $Q_{\mathrm{SN}}<0$, and $Q_{\mathrm{PD}}>0$, with curvature magnitudes growing rapidly at higher $k$ (reaching $Q_{\mathrm{SN}}=-203.732098$ and $Q_{\mathrm{PD}}=123.189005$ at $(2,5)$).

\begin{table}[htbp]
\centering\small
\caption{BM-2A SDOF quadratic tangency coefficients ($\zeta=0.05,\;r=0.7$) across five odd resonances.}
\label{tab:bm2a_q}
\resizebox{\linewidth}{!}{%
\begin{tabular}{ccccccccc}
\toprule
$(n,k)$ & $\omega^*$ & $b_g$ & $\sigma$ & $G_1$ & $\Gamma_1$ & $D$ & $Q_{\mathrm{SN}}$ & $Q_{\mathrm{PD}}$ \\
\midrule
$(1,1)$ & $1.997498$ & $0.333704$ & $-0.854468$ & $1.345559$ & $0.391259$ & $0.216705$ & $-6.271809$ & $+0.818267$ \\
$(2,1)$ & $3.994997$ & $0.066821$ & $-0.854468$ & $0.672779$ & $0.195629$ & $0.216705$ & $-1.255870$ & $+0.163850$ \\
$(2,3)$ & $1.331666$ & $1.274348$ & $-0.623860$ & $4.420860$ & $1.676523$ & $0.346888$ & $-76.275696$ & $+25.253356$ \\
$(2,5)$ & $0.798999$ & $2.700351$ & $-0.455490$ & $8.965938$ & $4.232309$ & $0.467992$ & $-203.732098$ & $+123.189005$ \\
$(1,5)$ & $0.399500$ & $1.188567$ & $-0.455490$ & $17.931876$ & $8.464617$ & $0.467992$ & $-89.673281$ & $+54.222002$ \\
\bottomrule
\end{tabular}
}
\end{table}

\begin{figure}[htbp]
\centering
\includegraphics[width=0.96\linewidth]{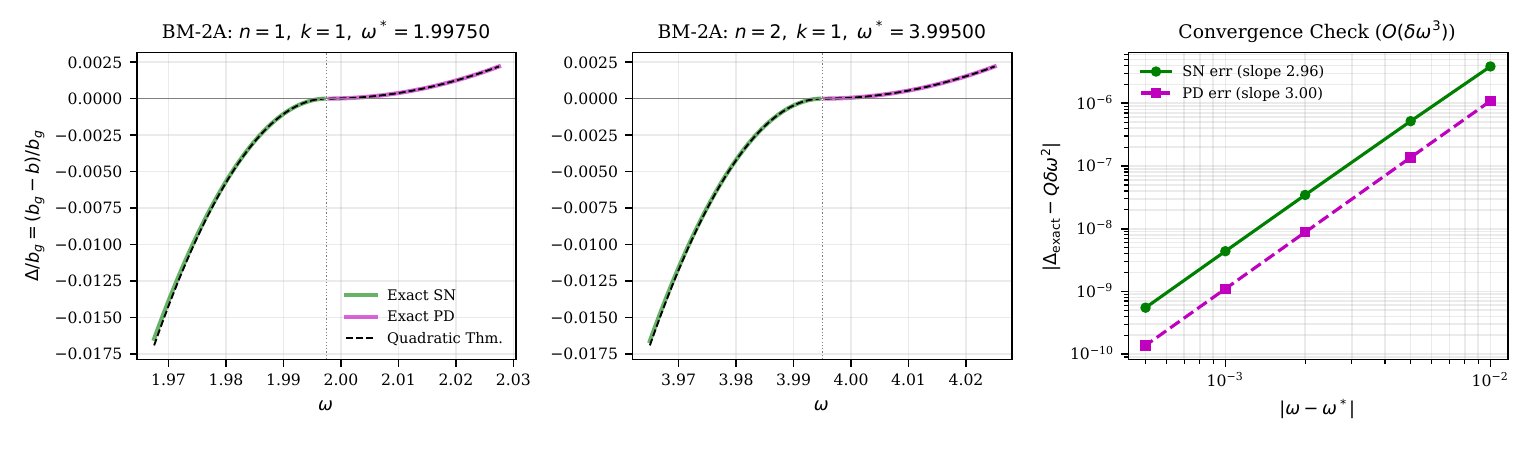}
\caption{BM-2A exact SN/PD curves versus Theorem~\ref{thm:quad_tangency} parabolic predictions at $(1,1)$ and $(2,1)$, together with $O(\delta\omega^3)$ convergence slopes ($2.96$ and $3.00$) at $(1,1)$.}
\label{fig:bm2a_quad}
\end{figure}

\begin{figure}[htbp]
\centering
\includegraphics[width=0.96\linewidth]{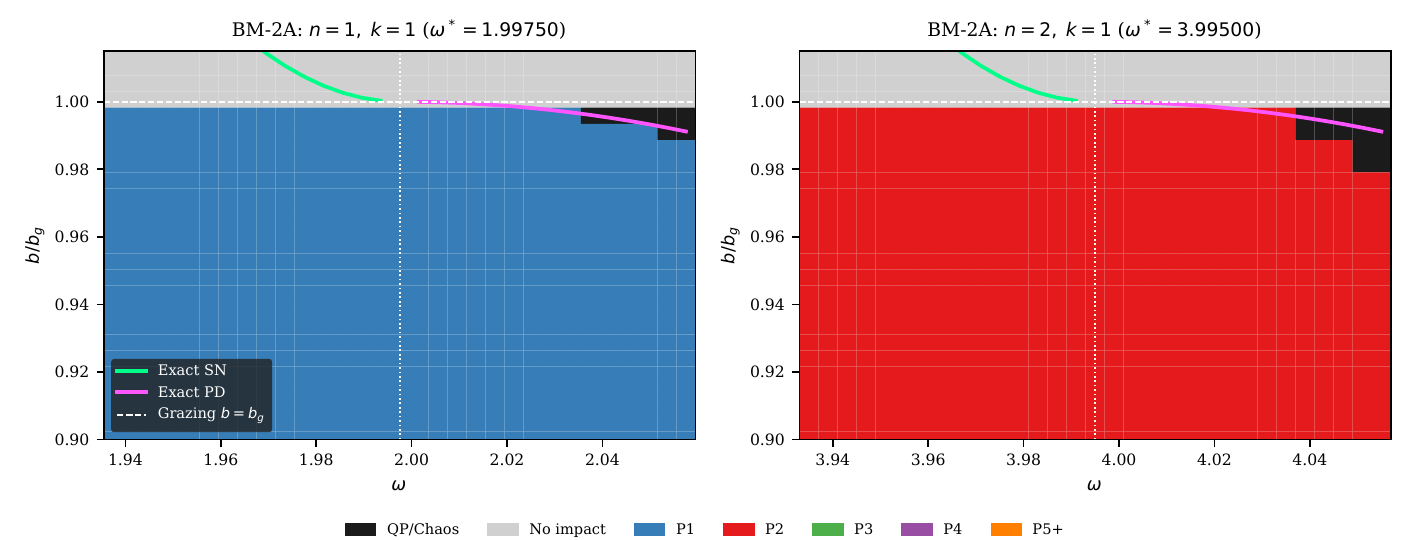}
\caption{BM-2A 2D attractor maps around $(1,1)$ ($\omega^*=1.99750$) and $(2,1)$ ($\omega^*=3.99500$) overlaid with exact SN and PD quadratic tangency curves.}
\label{fig:bm2a_maps}
\end{figure}

Table~\ref{tab:bm2a_conv} and Fig.~\ref{fig:bm2a_quad} verify the $O(\delta\omega^3)$ convergence of $Q\delta\omega^2$ against exact roots of~\eqref{eq:char_eq} over $|\delta\omega|\in[5\times 10^{-4},10^{-2}]$: relative errors shrink to $0.04\%/0.07\%$ at $(1,1)$ and $0.01\%/0.03\%$ at $(2,1)$ for $|\delta\omega|=0.0005$. Fig.~\ref{fig:bm2a_maps} overlays the exact SN/PD curves onto $31\times 25$ direct-simulation attractor maps, confirming exact SN fold-over into $b/b_g>1$ on the left and PD entry into $b/b_g<1$ on the right. Table~\ref{tab:bm2a_le} reports 2D QR Lyapunov spectra at a periodic point ($\omega=2.02, b=0.25$, sum error $8.88\times 10^{-16}$) and a chaotic point ($\omega=2.90, b=0.01$, $\lambda_1^{\mathrm{imp}}=+0.303567$, sum error $6.35\times 10^{-4}$).

\begin{table}[htbp]
\centering\small
\caption{BM-2A convergence of quadratic tangency predictions $Q\delta\omega^2$ toward exact SN and PD boundaries.}
\label{tab:bm2a_conv}
\resizebox{\linewidth}{!}{%
\begin{tabular}{cc|cccc|cccc}
\toprule
$(n,k)$ & $|\delta\omega|$ & $\Delta_{\mathrm{SN,exact}}$ & $Q_{\mathrm{SN}}\delta\omega^2$ & Abs.\ err. & Rel.\ err. & $\Delta_{\mathrm{PD,exact}}$ & $Q_{\mathrm{PD}}\delta\omega^2$ & Abs.\ err. & Rel.\ err. \\
\midrule
$(1,1)$ & $0.0100$ & $-6.3106\mathrm{e}{-4}$ & $-6.2718\mathrm{e}{-4}$ & $3.88\mathrm{e}{-6}$ & $0.61\%$ & $+8.0736\mathrm{e}{-5}$ & $+8.1827\mathrm{e}{-5}$ & $1.09\mathrm{e}{-6}$ & $1.35\%$ \\
$(1,1)$ & $0.0050$ & $-1.5731\mathrm{e}{-4}$ & $-1.5680\mathrm{e}{-4}$ & $5.19\mathrm{e}{-7}$ & $0.33\%$ & $+2.0320\mathrm{e}{-5}$ & $+2.0457\mathrm{e}{-5}$ & $1.37\mathrm{e}{-7}$ & $0.67\%$ \\
$(1,1)$ & $0.0020$ & $-2.5122\mathrm{e}{-5}$ & $-2.5087\mathrm{e}{-5}$ & $3.46\mathrm{e}{-8}$ & $0.14\%$ & $+3.2643\mathrm{e}{-6}$ & $+3.2731\mathrm{e}{-6}$ & $8.79\mathrm{e}{-9}$ & $0.27\%$ \\
$(1,1)$ & $0.0010$ & $-6.2762\mathrm{e}{-6}$ & $-6.2718\mathrm{e}{-6}$ & $4.37\mathrm{e}{-9}$ & $0.07\%$ & $+8.1717\mathrm{e}{-7}$ & $+8.1827\mathrm{e}{-7}$ & $1.10\mathrm{e}{-9}$ & $0.13\%$ \\
$(1,1)$ & $0.0005$ & $-1.5685\mathrm{e}{-6}$ & $-1.5680\mathrm{e}{-6}$ & $5.50\mathrm{e}{-10}$ & $0.04\%$ & $+2.0443\mathrm{e}{-7}$ & $+2.0457\mathrm{e}{-7}$ & $1.37\mathrm{e}{-10}$ & $0.07\%$ \\
\midrule
$(2,1)$ & $0.0100$ & $-1.2575\mathrm{e}{-4}$ & $-1.2559\mathrm{e}{-4}$ & $1.60\mathrm{e}{-7}$ & $0.13\%$ & $+1.6297\mathrm{e}{-5}$ & $+1.6385\mathrm{e}{-5}$ & $8.83\mathrm{e}{-8}$ & $0.54\%$ \\
$(2,1)$ & $0.0050$ & $-3.1424\mathrm{e}{-5}$ & $-3.1397\mathrm{e}{-5}$ & $2.73\mathrm{e}{-8}$ & $0.09\%$ & $+4.0852\mathrm{e}{-6}$ & $+4.0963\mathrm{e}{-6}$ & $1.11\mathrm{e}{-8}$ & $0.27\%$ \\
$(2,1)$ & $0.0020$ & $-5.0255\mathrm{e}{-6}$ & $-5.0235\mathrm{e}{-6}$ & $2.03\mathrm{e}{-9}$ & $0.04\%$ & $+6.5469\mathrm{e}{-7}$ & $+6.5540\mathrm{e}{-7}$ & $7.08\mathrm{e}{-10}$ & $0.11\%$ \\
$(2,1)$ & $0.0010$ & $-1.2561\mathrm{e}{-6}$ & $-1.2559\mathrm{e}{-6}$ & $2.66\mathrm{e}{-10}$ & $0.02\%$ & $+1.6376\mathrm{e}{-7}$ & $+1.6385\mathrm{e}{-7}$ & $8.85\mathrm{e}{-11}$ & $0.05\%$ \\
$(2,1)$ & $0.0005$ & $-3.1400\mathrm{e}{-7}$ & $-3.1397\mathrm{e}{-7}$ & $3.39\mathrm{e}{-11}$ & $0.01\%$ & $+4.0951\mathrm{e}{-8}$ & $+4.0963\mathrm{e}{-8}$ & $1.11\mathrm{e}{-11}$ & $0.03\%$ \\
\bottomrule
\end{tabular}
}
\end{table}

\begin{table}[htbp]
\centering\small
\caption{BM-2A 2D QR Lyapunov spectra at representative periodic and chaotic points.}
\label{tab:bm2a_le}
\resizebox{\linewidth}{!}{%
\begin{tabular}{ccccccc}
\toprule
Regime & $(\omega,\,b)$ & $\bar{\tau}$ / $N_{\mathrm{ok}}$ & $\lambda_1^{\mathrm{imp}},\;\lambda_2^{\mathrm{imp}}$ & $\sum\lambda_i^{\mathrm{imp}}$ & $\tr(\mathbf{A}_W)\bar{\tau}+2\ln r$ & Error \\
\midrule
Periodic & $(2.02,\,0.25)$ & $3.110488$ / $500$ & $-0.512197,\;-0.512201$ & $-1.024399$ & $-1.024399$ & $8.88\times 10^{-16}$ \\
Chaotic & $(2.90,\,0.01)$ & $1.719765$ / $800$ & $+0.303567,\;-1.189528$ & $-0.885961$ & $-0.885326$ & $6.35\times 10^{-4}$ \\
\bottomrule
\end{tabular}
}
\end{table}

\subsection{BM-2B: 2-DOF modal correction, weak degeneracy, and codimension-three resonance}

\begin{figure}[htbp]
\centering
\includegraphics[width=0.96\linewidth]{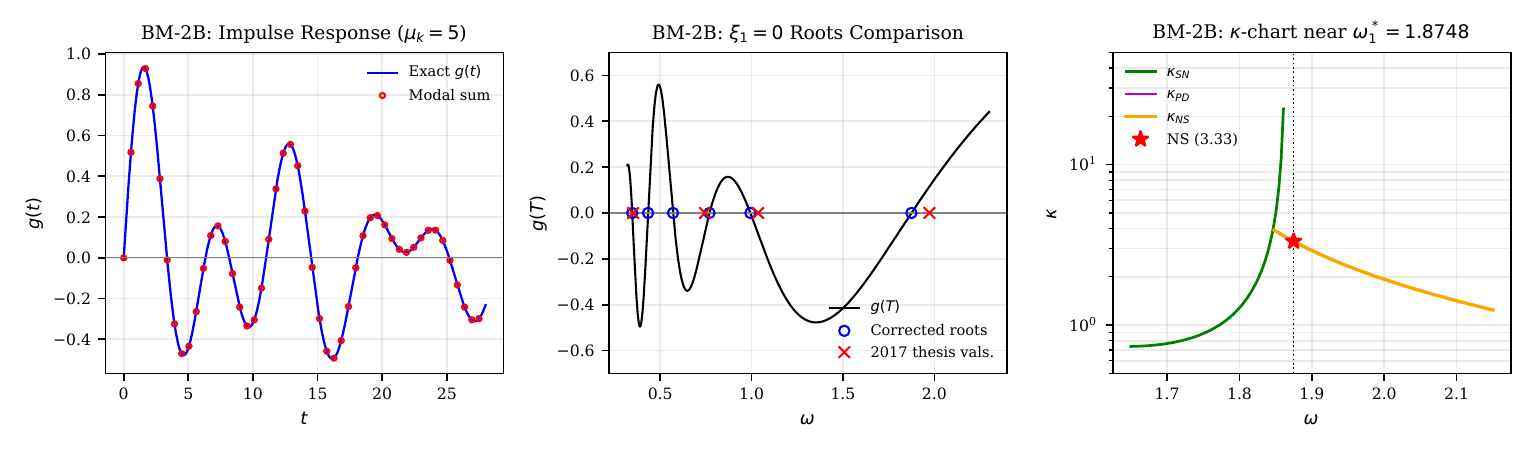}
\caption{BM-2B modal impulse response verification, $\xi_1=0$ root comparison against 2017 thesis values, and $\kappa$-chart near $\omega_1^*=1.8748$ ($\kappa_{\mathrm{NS}}=3.3297$).}
\label{fig:bm2b_roots}
\end{figure}

For the classically damped 2-DOF chain ($\mu_m=10$, $\mu_k=5$, $\zeta=0.05$, $f_2=0$, $r=0.7$), $\max_{i\neq j}|C_{\mathrm{mod},ij}|=6.94\times 10^{-18}$ and the modal sum~\eqref{eq:g_modal} agrees with matrix exponentials to $4.44\times 10^{-16}$ (Table~\ref{tab:bm2b_modal}). Table~\ref{tab:bm2b_roots_n1} lists all six $n=1$ weak-degeneracy roots in $[0.30,2.50]$, correcting the four 2017 thesis values (deviations $0.004575$--$0.098543$) and recovering two omitted roots, notably $\omega^*=0.433486$ where $g(2T)=+0.004630$. Fig.~\ref{fig:bm2b_roots} illustrates the modal impulse response, root comparison, and $\kappa$-chart near $\omega_1^*=1.874767$.

\begin{table}[htbp]
\centering\small
\caption{Classical modal parameters for BM-2B ($\mu_k=5$) and BM-2C (3-DOF).}
\label{tab:bm2b_modal}
\resizebox{\linewidth}{!}{%
\begin{tabular}{lccccc}
\toprule
System & Mode $k$ & $\omega_k$ & $\eta_k$ & $\omega_{dk}$ & Weight $c_k$ \\
\midrule
\multirow{2}{*}{BM-2B ($\mu_k=5$)} & $1$ & $0.652560$ & $0.021292$ & $0.652212$ & $0.232739$ \\
 & $2$ & $1.083589$ & $0.058708$ & $1.081998$ & $0.767261$ \\
\midrule
\multirow{3}{*}{BM-2C (3-DOF)} & $1$ & $0.346431$ & $0.003600$ & $0.346412$ & $0.041043$ \\
 & $2$ & $1.082782$ & $0.035173$ & $1.082211$ & $0.168649$ \\
 & $3$ & $1.508057$ & $0.068227$ & $1.506513$ & $0.790309$ \\
\bottomrule
\end{tabular}
}
\end{table}

\begin{table}[htbp]
\centering\small
\caption{All six BM-2B ($\mu_k=5$) $n=1$ weak-degeneracy roots versus 2017 master's thesis values.}
\label{tab:bm2b_roots_n1}
\resizebox{\linewidth}{!}{%
\begin{tabular}{ccccccc}
\toprule
No. & Corrected $\omega^*$ & $b_g(\omega^*)$ & $a_+^*(\omega^*)$ & $\xi_1$ res. & $g(2T)$ & 2017 thesis (diff.) \\
\midrule
1 & $1.874767$ & $0.401548$ & $1.411339$ & $-2.90\times 10^{-14}$ & $+0.102863$ & $1.973310$ ($+0.098543$) \\
2 & $0.993567$ & $3.157418$ & $3.116927$ & $+2.06\times 10^{-15}$ & $+0.555140$ & $1.035750$ ($+0.042183$) \\
3 & $0.769828$ & $0.467533$ & $0.277077$ & $+2.29\times 10^{-16}$ & $-0.489101$ & $0.744810$ ($-0.025018$) \\
4 & $0.570072$ & $3.136416$ & $1.019281$ & $-1.51\times 10^{-15}$ & $+0.030457$ & Not recorded \\
5 & $0.433486$ & $1.752049$ & $0.329228$ & $-6.89\times 10^{-17}$ & $+0.004630$ & Not recorded \\
6 & $0.346935$ & $1.488542$ & $0.179167$ & $-1.08\times 10^{-13}$ & $-0.080404$ & $0.351510$ ($+0.004575$) \\
\bottomrule
\end{tabular}
}
\end{table}

\begin{figure}[htbp]
\centering
\includegraphics[width=0.96\linewidth]{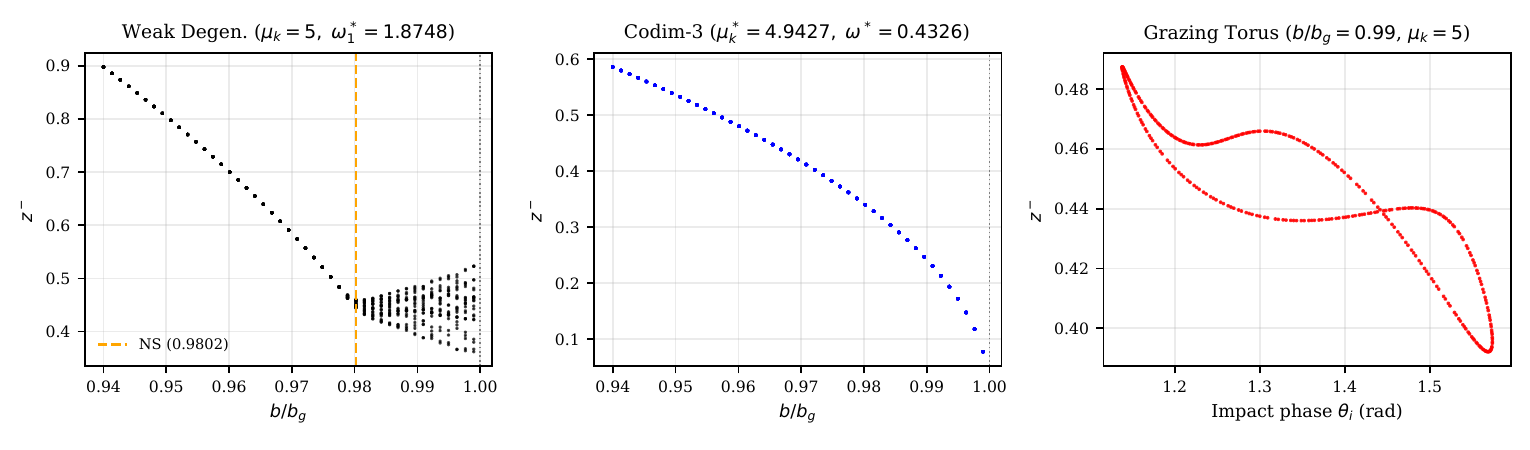}
\caption{BM-2B comparison between weak degeneracy ($\mu_k=5,\;\omega_1^*=1.8748$, NS cutoff at $b/b_g=0.9802$), codimension-three double resonance ($\mu_k^*=4.9427,\;\omega^*=0.4326$), and the grazing torus at $b/b_g=0.99$.}
\label{fig:bm2b_torus}
\end{figure}

At $\omega_1^*=1.874767$, the polynomial $N_1(\lambda)$ retains coefficients $0.0$, $-1.31\times 10^{-14}$, $+0.102863$, $-0.052191$, and $-5.00\times 10^{-16}$, cutting off stability via an NS bifurcation at $\kappa_{\mathrm{NS}}=3.329709$ ($\vartheta_{\mathrm{NS}}=2.275405\text{ rad}$, $b_{\mathrm{NS}}/b_g=0.980225$, $z_{\mathrm{NS}}=0.444169$). Table~\ref{tab:asymp_weak} confirms the $O(z^{-1/2})$ divergence law for both BM-2B (slope $-0.500637$) and BM-2C (slope $-0.498735$). At $b/b_g=0.99$, direct simulation captures a smooth closed grazing torus (Fig.~\ref{fig:bm2b_torus}) with 4D QR Lyapunov spectrum $-0.004948$, $-0.068028$, $-0.563775$, and $-0.612655$ (dissipation error $2.29\times 10^{-4}$ vs.\ theory $-1.249636$).

\begin{table}[htbp]
\centering\small
\caption{Verification of $O(z^{-1/2})$ singular multiplier asymptotics for BM-2B ($\omega_1^*=1.874767$) and BM-2C ($\omega^*=1.496458$).}
\label{tab:asymp_weak}
\resizebox{\linewidth}{!}{%
\begin{tabular}{lccccccc}
\toprule
Case (theory $\kappa_1$) & $z$ & $|\lambda_s|$ & $\operatorname{Re}(\lambda_s)$ & $|\operatorname{Im}(\lambda_s)|$ & $|\lambda_s|^2 z$ & Rel.\ err. & Slope \\
\midrule
\multirow{4}{*}{BM-2B ($0.246798$)} & $10^{-2}$ & $4.944354$ & $-0.385307$ & $4.929318$ & $0.244466$ & $9.45\times 10^{-3}$ & \multirow{4}{*}{$-0.500637$} \\
 & $10^{-3}$ & $15.701914$ & $-0.375528$ & $15.697422$ & $0.246550$ & $1.00\times 10^{-3}$ & \\
 & $10^{-4}$ & $49.676232$ & $-0.374561$ & $49.674820$ & $0.246773$ & $1.01\times 10^{-4}$ & \\
 & $10^{-5}$ & $157.097172$ & $-0.374464$ & $157.096726$ & $0.246795$ & $1.01\times 10^{-5}$ & \\
\midrule
\multirow{4}{*}{BM-2C ($1.246551$)} & $10^{-2}$ & $11.270679$ & $-0.946184$ & $11.230892$ & $1.270282$ & $1.90\times 10^{-2}$ & \multirow{4}{*}{$-0.498735$} \\
 & $10^{-3}$ & $35.340823$ & $-0.956201$ & $35.327885$ & $1.248974$ & $1.94\times 10^{-3}$ & \\
 & $10^{-4}$ & $111.659913$ & $-0.957230$ & $111.655810$ & $1.246794$ & $1.95\times 10^{-4}$ & \\
 & $10^{-5}$ & $353.068703$ & $-0.957334$ & $353.067405$ & $1.246575$ & $1.95\times 10^{-5}$ & \\
\bottomrule
\end{tabular}
}
\end{table}

\begin{figure}[htbp]
\centering
\includegraphics[width=0.96\linewidth]{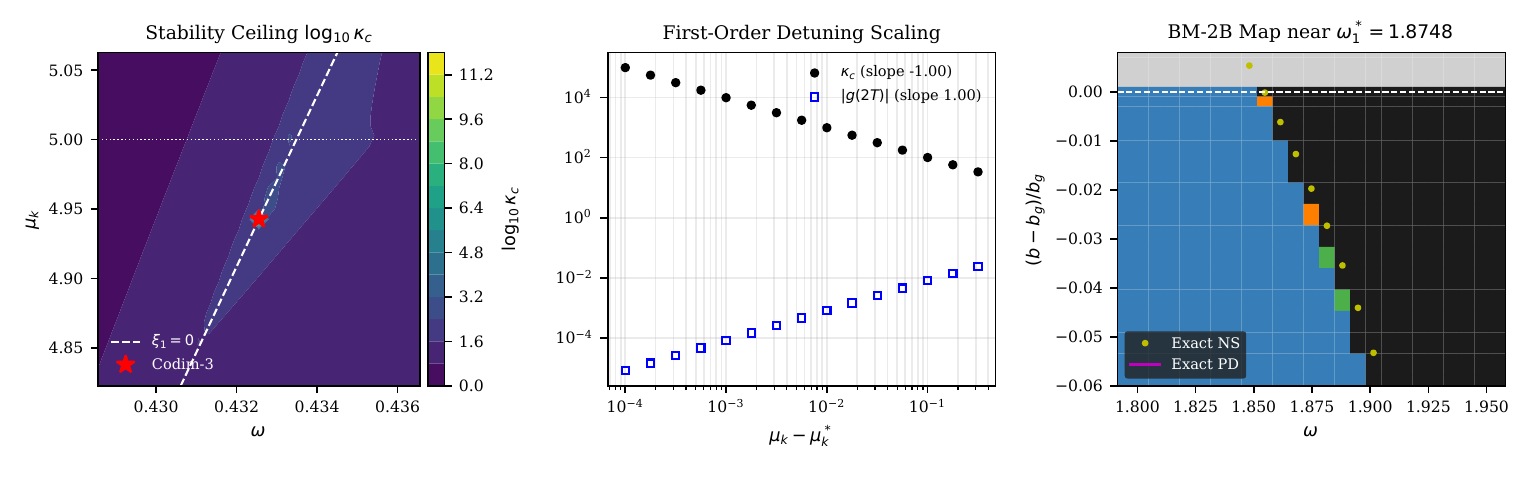}
\caption{BM-2B stability ceiling $\log_{10}\kappa_c$ contours, first-order detuning power laws (slopes $-1.00$ and $+1.00$), and 2D attractor map near $\omega_1^*=1.8748$.}
\label{fig:bm2b_codim3_maps}
\end{figure}

Locking $(m_1,m_2)=(3,5)$ locates the codimension-three double resonance at $\mu_k^*=4.942676$ ($\omega_{d1}=0.648833$, $\omega_{d2}=1.081388$, $\omega^*=0.432555$, $b_g=1.758615$), where $g(T\text{--}4T)=(9.38\times 10^{-16},-5.85\times 10^{-16},-1.16\times 10^{-16},1.60\times 10^{-16})$, $\max|N_1\text{ coeff.}|=1.78\times 10^{-15}$, and $\sigma(\mathbf{S}_0\mathbf{E}_1)=\{-0.65322,-0.65322,+0.33664,+0.33664\}$ lies strictly inside the unit disk. Fig.~\ref{fig:bm2b_torus} contrasts NS torus breakup at $\omega_1^*=1.8748$ against continuous stable emergence up to $b/b_g\to 1$ at codimension three. Table~\ref{tab:bm2b_detuning} and Fig.~\ref{fig:bm2b_codim3_maps} confirm the Theorem~\ref{thm:detuning} scaling slopes $\kappa_c\propto(\delta\mu_k)^{-0.9994}$ and $|g(2T)|\propto(\delta\mu_k)^{+0.9993}$, showing that at $\mu_k=5$ ($\omega=0.433486$) the stability ceiling reaches $\kappa_c=173.842149$ ($z_c=0.001894$, $\Delta_c/b_g=2.80\times 10^{-6}$).

\begin{table}[htbp]
\centering\small
\caption{BM-2B 15-point first-order detuning sweep along $\xi_1=0$ away from $\mu_k^*=4.942676$.}
\label{tab:bm2b_detuning}
\resizebox{\linewidth}{!}{%
\begin{tabular}{cccccc|cccccc}
\toprule
$\delta\mu_k$ & $\omega$ & $\kappa_c$ & $|g(2T)|$ & $z_c$ & $\Delta_c/b_g$ & $\delta\mu_k$ & $\omega$ & $\kappa_c$ & $|g(2T)|$ & $z_c$ & $\Delta_c/b_g$ \\
\midrule
$1.00\mathrm{e}{-4}$ & $0.432557$ & $98431.88$ & $8.19\mathrm{e}{-6}$ & $3.34\mathrm{e}{-6}$ & $8.72\mathrm{e}{-12}$ & $1.00\mathrm{e}{-2}$ & $0.432718$ & $986.38$ & $8.17\mathrm{e}{-4}$ & $3.34\mathrm{e}{-4}$ & $8.68\mathrm{e}{-8}$ \\
$1.78\mathrm{e}{-4}$ & $0.432558$ & $55353.22$ & $1.46\mathrm{e}{-5}$ & $5.94\mathrm{e}{-6}$ & $2.76\mathrm{e}{-11}$ & $1.78\mathrm{e}{-2}$ & $0.432844$ & $555.60$ & $1.45\mathrm{e}{-3}$ & $5.92\mathrm{e}{-4}$ & $2.74\mathrm{e}{-7}$ \\
$3.16\mathrm{e}{-4}$ & $0.432560$ & $31128.31$ & $2.59\mathrm{e}{-5}$ & $1.06\mathrm{e}{-5}$ & $8.71\mathrm{e}{-11}$ & $3.16\mathrm{e}{-2}$ & $0.433068$ & $313.37$ & $2.57\mathrm{e}{-3}$ & $1.05\mathrm{e}{-3}$ & $8.62\mathrm{e}{-7}$ \\
$5.62\mathrm{e}{-4}$ & $0.432564$ & $17505.64$ & $4.61\mathrm{e}{-5}$ & $1.88\mathrm{e}{-5}$ & $2.76\mathrm{e}{-10}$ & $5.62\mathrm{e}{-2}$ & $0.433468$ & $177.17$ & $4.54\mathrm{e}{-3}$ & $1.86\mathrm{e}{-3}$ & $2.70\mathrm{e}{-6}$ \\
$1.00\mathrm{e}{-3}$ & $0.432572$ & $9845.05$ & $8.19\mathrm{e}{-5}$ & $3.34\mathrm{e}{-5}$ & $8.71\mathrm{e}{-10}$ & $1.00\mathrm{e}{-1}$ & $0.434180$ & $100.61$ & $7.99\mathrm{e}{-3}$ & $3.28\mathrm{e}{-3}$ & $8.40\mathrm{e}{-6}$ \\
$1.78\mathrm{e}{-3}$ & $0.432584$ & $5537.19$ & $1.46\mathrm{e}{-4}$ & $5.94\mathrm{e}{-5}$ & $2.75\mathrm{e}{-9}$ & $1.78\mathrm{e}{-1}$ & $0.435448$ & $57.62$ & $1.39\mathrm{e}{-2}$ & $5.73\mathrm{e}{-3}$ & $2.58\mathrm{e}{-5}$ \\
$3.16\mathrm{e}{-3}$ & $0.432607$ & $3114.70$ & $2.59\mathrm{e}{-4}$ & $1.06\mathrm{e}{-4}$ & $8.71\mathrm{e}{-9}$ & $3.16\mathrm{e}{-1}$ & $0.437712$ & $33.53$ & $2.36\mathrm{e}{-2}$ & $9.87\mathrm{e}{-3}$ & $7.69\mathrm{e}{-5}$ \\
$5.62\mathrm{e}{-3}$ & $0.432647$ & $1752.43$ & $4.60\mathrm{e}{-4}$ & $1.88\mathrm{e}{-4}$ & $2.75\mathrm{e}{-8}$ & \multicolumn{6}{c}{$\mu_k=5$ proximity: $\omega=0.433486,\;\kappa_c=173.84,\;\Delta_c/b_g=2.80\mathrm{e}{-6}$} \\
\bottomrule
\end{tabular}
}
\end{table}

\subsection{BM-2C: 3-DOF fixed-stop chain ($p=3$) and 6D Lyapunov spectra}

For BM-2C ($\mathbf{M}=\diag(1,2,1.5)$, $\mathbf{C}=0.06\mathbf{K}$, $\mathbf{F}=(1,0.2,0)^\top$, $r=0.75$), modal decoupling error is $5.64\times 10^{-18}$ with weights $0.041043$, $0.168649$, and $0.790309$ (Table~\ref{tab:bm2b_modal}). Nine $m=1$ weak-degeneracy roots appear in $[0.25,2.50]$ (Appendix~\ref{app:roots}, Table~\ref{tab:app_bm2c_roots}). At the highest root $\omega^*=1.496458$ ($b_g=3.542213$, $a_+^*=7.932385$, $g(2T)=+0.089798$), the 6th-order $\kappa$-chart cuts off stability at $\kappa_{\mathrm{NS}}=2.918601$ ($\vartheta_{\mathrm{NS}}=1.872992\text{ rad}$), and singular multipliers diverge with slope $-0.498735$ (Table~\ref{tab:asymp_weak}). Across 32 values of $b/b_g\in[0.35,1.02]$, 6D QR Lyapunov analysis identifies 28 periodic points, 3 quasiperiodic points (peak $\lambda_1^{\mathrm{imp}}=+0.009468$ at $b/b_g=0.652581$), and 1 non-impacting point ($b/b_g=1.02$). Table~\ref{tab:bm2c_le} displays the full 6D long-time spectra verifying~\eqref{eq:sum_le} to $1.04\times 10^{-12}$ (periodic) and $1.26\times 10^{-4}$ (quasiperiodic).

\begin{table}[htbp]
\centering\small
\caption{BM-2C long-time 6D QR Lyapunov spectra at $\omega^*=1.496458$.}
\label{tab:bm2c_le}
\resizebox{\linewidth}{!}{%
\begin{tabular}{lcccc}
\toprule
Regime & $b$ ($\bar{\tau}$ / $N_{\mathrm{ok}}$) & Full 6D spectrum $\lambda_1^{\mathrm{imp}}\ge\cdots\ge\lambda_6^{\mathrm{imp}}$ & Measured / theory sum & Error \\
\midrule
Periodic & $2.541252$ ($16.7948$ / $259$) & $(-0.0972,\,-0.1013,\,-0.6715,\,-0.6755,\,-1.3053,\,-1.3188)$ & $-4.169455$ / $-4.169455$ & $1.04\times 10^{-12}$ \\
Quasiperiodic & $1.948217$ ($9.5787$ / $590$) & $(-0.0044,\,-0.2056,\,-0.2418,\,-0.6079,\,-0.6609,\,-0.9047)$ & $-2.625324$ / $-2.625198$ & $1.26\times 10^{-4}$ \\
\bottomrule
\end{tabular}
}
\end{table}

\subsection{Solver efficiency ablation, design guidance, and limitations}

\begin{figure}[htbp]
\centering
\includegraphics[width=0.96\linewidth]{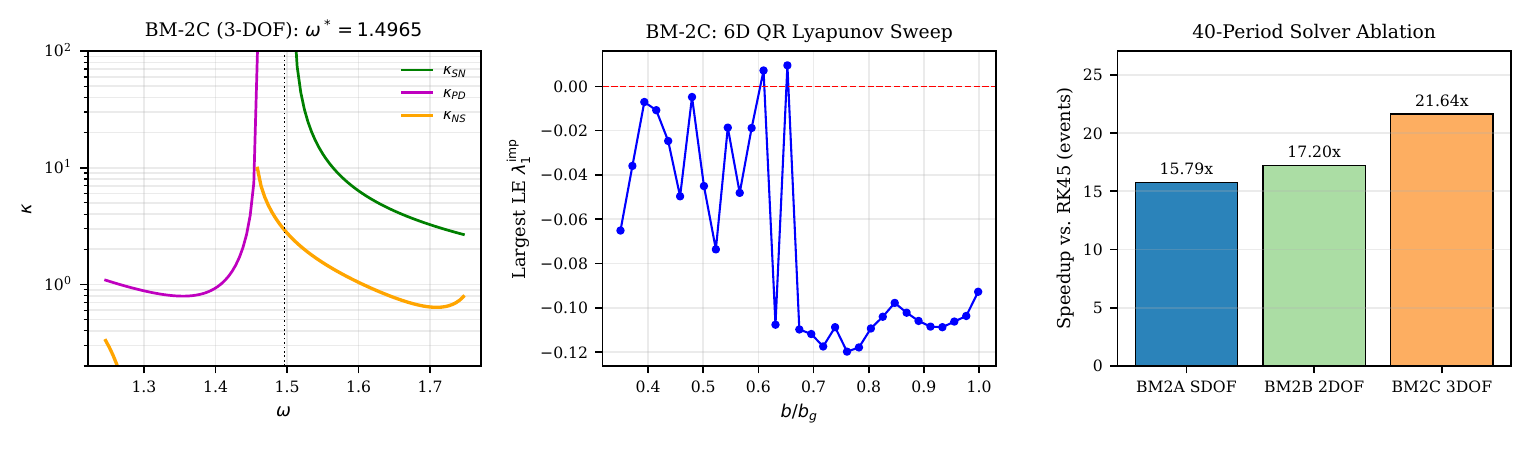}
\caption{BM-2C 6th-order $\kappa$-chart, 6D QR Lyapunov sweep at $\omega^*=1.496458$, and 40-period solver speedup relative to RK45 with events.}
\label{fig:bm2c_ablation}
\end{figure}

Table~\ref{tab:efficiency} and Fig.~\ref{fig:bm2c_ablation} benchmark Algorithm~\ref{alg:exact_sim} against \texttt{scipy.\allowbreak integrate.\allowbreak solve\_ivp} (RK45 with root-finding events) over 40 forcing periods. Impact counts agree identically ($24/24$, $40/40$, $14/14$) with final-state relative differences of $7.53\times 10^{-11}$--$3.34\times 10^{-9}$, while the piecewise-exponential solver runs $15.79\times$--$21.64\times$ faster.

\begin{table}[htbp]
\centering\small
\caption{Efficiency ablation over 40 forcing periods: piecewise-exponential solver vs.\ RK45 with events.}
\label{tab:efficiency}
\resizebox{\linewidth}{!}{%
\begin{tabular}{lcccccc}
\toprule
Benchmark & $(\omega,\,b)$ & Impacts (exact/RK45) & Exact / ms & RK45 / ms & Speedup & Rel.\ state diff. \\
\midrule
BM-2A (1-DOF) & $(2.300000,\,0.250000)$ & $24$ / $24$ & $37.36$ & $616.70$ & $15.79\times$ & $3.34\times 10^{-9}$ \\
BM-2B (2-DOF) & $(1.800000,\,0.350000)$ & $40$ / $40$ & $38.71$ & $652.96$ & $17.20\times$ & $7.53\times 10^{-11}$ \\
BM-2C (3-DOF) & $(1.496458,\,2.656660)$ & $14$ / $14$ & $38.81$ & $918.52$ & $21.64\times$ & $8.26\times 10^{-10}$ \\
\bottomrule
\end{tabular}
}
\end{table}

Three practical design conclusions emerge: (1) near odd SDOF resonances, clearances must account for SN fold-over into $b>b_g$ on the $G_1\delta\omega<0$ side and steep PD boundaries (large $|Q_{\mathrm{PD}}|$) on the opposite side; (2) in 2-DOF chains, slight stiffness offsets from codimension-three double resonance produce narrow torus bands ($\Delta_c/b_g=2.80\times 10^{-6}$ at $\mu_k=5$) that follow $\kappa_c\propto|\delta\mu_k|^{-1}$, whereas high-frequency weak degeneracies trigger wide torus windows ($b/b_g=0.9802$); and (3) for $p\ge 3$ fixed stops, codimension-$4$ tuning is impractical, making the $\kappa_{\mathrm{NS}}$ margin and 6D QR spectra the operative stability indicators. Limitations include the requirement of linear time-invariant free flight, unilateral single-stop geometry, and instantaneous rigid restitution.

\section{Conclusions}

We formulated a self-contained reflection-coordinate theory for quadratic tangency and codimension-three double resonance in fixed-stop MDOF vibro-impact oscillators:
\begin{enumerate}[leftmargin=2em,itemsep=2pt]
  \item $\mathbf{S}_W=\diag(-1,1,\dots,1)$ preserves $|\det\mathbf{S}_W|=1$ and simultaneous diagonality of $\mathbf{M}_W$ and $Dg_W=\diag(1,-r,1,\dots,1)$, while the modal sum $g(t)=\sum c_k e^{-\eta_k t}\sin(\omega_{dk}t)/\omega_{dk}$ matches matrix exponentials to $0.0$--$2.94\times 10^{-15}$.
  \item At $p=1$, Theorem~\ref{thm:quad_tangency} independently recovers from the global characteristic equation the closed-form SDOF quadratic tangency coefficients $Q_{\mathrm{SN}},Q_{\mathrm{PD}}$ and side-selectivity laws $G_1\delta\omega\lessgtr 0$ (matching local resonant-grazing theory~\cite{simpson2026}; $O(\delta\omega^3)$ slopes $2.9597/2.9974$ at $(1,1)$ and $2.8348/2.9995$ at $(2,1)$) and clarifies the algebraic transition to $p\ge 2$ breakdown.
  \item For $p\ge 2$, $\xi_n=0$ yields only weak degeneracy with $O(z^{-1/2})$ diverging multipliers (slopes $-0.5006$ and $-0.4987$), whereas complete degeneracy demands codimension $p+1$.
  \item In BM-2B, we corrected the 2017 thesis roots, identified codimension-three double resonance at $\mu_k^*=4.942676$, $\omega^*=0.432555$, confirmed first-order detuning slopes $-0.9994/+0.9993$, and accelerated 40-period simulation by $15.79\times$--$21.64\times$ over RK45.
\end{enumerate}

\section*{CRediT authorship contribution statement}
\textbf{Yumu Lu}: Conceptualization, Methodology, Software, Validation, Formal analysis, Investigation, Visualization, Writing -- original draft, Writing -- review \& editing.

\section*{Declaration of competing interest}
The author declares that he has no known competing financial interests or personal relationships that could have appeared to influence the work reported in this paper.

\section*{Funding}
This research received no specific grant from any funding agency in the public, commercial, or not-for-profit sectors.

\section*{Data availability}
The complete Python reproduction script, numerical JSON results, and vector figures generated in this study are available from the corresponding author upon reasonable request.

\appendix
\section{Supplementary proof, explicit matrices, and full root listings}\label{app:roots}

\subsection{Induction proof of Markov equivalence}\label{app:markov}
Set $\bm{\ell}_j=\mathbf{e}_x^\top\mathbf{E}_n(\mathbf{S}_0\mathbf{E}_n)^{j-1}$, $h_j=\bm{\ell}_j\widehat{\mathbf{w}}_W$, and $k_j=\bm{\ell}_j\mathbf{A}_W\widehat{\mathbf{w}}_W$. Substituting~\eqref{eq:salt_rank1} into $\bm{\ell}_{j+1}=\bm{\ell}_j\mathbf{S}_0\mathbf{E}_n$ and using $\mathbf{A}_W\mathbf{E}_n=\mathbf{E}_n\mathbf{A}_W$ yields $\bm{\ell}_{j+1}=\bm{\ell}_j\mathbf{E}_n-(1+r)(h_j\mathbf{e}_x^\top\mathbf{A}_W\mathbf{E}_n+k_j\mathbf{e}_x^\top\mathbf{E}_n)$. For $j=1$, $h_1=g(nT)$; for $j=2$, $h_2=g(2nT)-2(1+r)g(nT)\dot{g}(nT)$. By induction, if $h_i=g(inT)=0$ for all $i<j$, every lower-order term in $\bm{\ell}_j\widehat{\mathbf{w}}_W$ vanishes, leaving $h_j=g(jnT)$ and proving~\eqref{eq:markov_equiv}.

\subsection{Explicit $\mathbf{S}_0^{(W)}$ and transformed system matrices}
Using the second column $\mathbf{A}_W\widehat{\mathbf{w}}_W$ of $\mathbf{A}_W$, the base saltation matrices for BM-2A ($r=0.7$), BM-2B ($r=0.7$), and BM-2C ($r=0.75$) read
\begin{equation*}
\begin{aligned}
\mathbf{S}_0^{(2\mathrm{A})}&=\begin{bmatrix}-0.700 & 0\\+0.170 & -0.700\end{bmatrix},\qquad
\mathbf{S}_0^{(2\mathrm{B})}=\begin{bmatrix}-0.700&0&0&0\\+0.170&-0.700&0&0\\0&0&1&0\\+0.017&0&0&1\end{bmatrix},\\[4pt]
\mathbf{S}_0^{(2\mathrm{C})}&=\begin{bmatrix}-0.750&0&0&0&0&0\\+0.210&-0.750&0&0&0&0\\0&0&1&0&0&0\\+0.042&0&0&1&0&0\\0&0&0&0&1&0\\0&0&0&0&0&1\end{bmatrix}.
\end{aligned}
\end{equation*}
Transformed matrices are: BM-2A: $\mathbf{M}_W=[1]$, $\mathbf{K}_W=[1]$, $\mathbf{C}_W=[0.1]$, $\mathbf{F}_W=[-1]$, $\tr(\mathbf{A}_W)=-0.100000$; BM-2B ($\mu_k=5$): $\mathbf{M}_W=\diag(1,10)$, $\mathbf{K}_W=\bigl[\begin{smallmatrix}1&1\\1&6\end{smallmatrix}\bigr]$, $\mathbf{C}_W=0.1\mathbf{K}_W$, $\mathbf{F}_W=[-1,0]^\top$, $\tr(\mathbf{A}_W)=-0.160000$; BM-2C: $\mathbf{M}_W=\diag(1,2,1.5)$, $\mathbf{F}_W=[-1,0.2,0]^\top$, $\tr(\mathbf{A}_W)=-0.214000$, and
\begin{equation*}
\mathbf{K}_W^{(2\mathrm{C})}=\begin{bmatrix}2.0&0.8&0.0\\0.8&1.8&-1.0\\0.0&-1.0&1.0\end{bmatrix},\qquad
\mathbf{C}_W^{(2\mathrm{C})}=\begin{bmatrix}0.120&0.048&0.000\\0.048&0.108&-0.060\\0.000&-0.060&0.060\end{bmatrix}.
\end{equation*}

\subsection{Complete BM-2B ($n=2$) and BM-2C ($m=1$) root listings}
Tables~\ref{tab:app_bm2b_n2} and~\ref{tab:app_bm2c_roots} record all 10 BM-2B $n=2$ roots and all 9 BM-2C $m=1$ roots.

\begin{table}[htbp]
\centering\small
\caption{All 10 $n=2$ weak-degeneracy roots for BM-2B ($\mu_k=5$, $\omega\in[0.30,4.20]$).}
\label{tab:app_bm2b_n2}
\resizebox{\linewidth}{!}{%
\begin{tabular}{cccc|cccc}
\toprule
$\omega^*$ & $b_g$ & $\xi_2$ res. & $g(4T)$ & $\omega^*$ & $b_g$ & $\xi_2$ res. & $g(4T)$ \\
\midrule
$3.749533$ & $0.076580$ & $+1.27\mathrm{e}{-15}$ & $+0.102863$ & $0.693871$ & $2.860030$ & $+5.94\mathrm{e}{-15}$ & $-0.080404$ \\
$1.987134$ & $0.341515$ & $-5.09\mathrm{e}{-16}$ & $+0.555140$ & $0.498885$ & $2.132679$ & $-1.30\mathrm{e}{-13}$ & $+0.088201$ \\
$1.539656$ & $0.753054$ & $+1.47\mathrm{e}{-15}$ & $-0.489101$ & $0.433747$ & $1.753145$ & $+2.10\mathrm{e}{-16}$ & $+0.006339$ \\
$1.140145$ & $4.373492$ & $-8.45\mathrm{e}{-15}$ & $+0.030457$ & $0.381849$ & $1.575091$ & $+4.33\mathrm{e}{-17}$ & $-0.063587$ \\
$0.866972$ & $1.124959$ & $-1.77\mathrm{e}{-16}$ & $+0.004630$ & $0.320072$ & $1.434518$ & $-8.11\mathrm{e}{-16}$ & $+0.053476$ \\
\bottomrule
\end{tabular}
}
\end{table}

\begin{table}[htbp]
\centering\small
\caption{All 9 $m=1$ weak-degeneracy roots for 3-DOF BM-2C ($p=3$, $\omega\in[0.25,2.50]$).}
\label{tab:app_bm2c_roots}
\resizebox{\linewidth}{!}{%
\begin{tabular}{ccccccc}
\toprule
No. & $\omega^*$ & $b_g$ & $a_+^*$ & $\xi_1$ res. & $\xi_1'(\omega^*)$ & $g(2T)$ \\
\midrule
1 & $1.496458$ & $3.542213$ & $7.932385$ & $+3.27\mathrm{e}{-15}$ & $-22.4471$ & $+0.089798$ \\
2 & $0.945953$ & $1.164838$ & $1.042328$ & $+4.94\mathrm{e}{-16}$ & $+4.5492$ & $+0.177223$ \\
3 & $0.776458$ & $0.670860$ & $0.404453$ & $-2.46\mathrm{e}{-18}$ & $-2.1460$ & $-0.274411$ \\
4 & $0.625939$ & $0.429753$ & $0.168377$ & $-1.10\mathrm{e}{-16}$ & $+1.8480$ & $-0.034149$ \\
5 & $0.499809$ & $0.123661$ & $0.030892$ & $-1.05\mathrm{e}{-15}$ & $-0.5047$ & $+0.143993$ \\
6 & $0.439545$ & $0.266922$ & $0.051569$ & $-1.99\mathrm{e}{-14}$ & $+1.0677$ & $-0.134366$ \\
7 & $0.369302$ & $3.108113$ & $0.423896$ & $-7.13\mathrm{e}{-14}$ & $-11.3867$ & $-0.066520$ \\
8 & $0.323985$ & $4.487773$ & $0.471064$ & $-3.12\mathrm{e}{-15}$ & $+6.3985$ & $+0.078028$ \\
9 & $0.306491$ & $2.830703$ & $0.265907$ & $-2.49\mathrm{e}{-16}$ & $-3.6882$ & $+0.088018$ \\
\bottomrule
\end{tabular}
}
\end{table}

\end{document}